\documentclass{article}

\usepackage{microtype}
\usepackage{graphicx}
\usepackage{subcaption}
\usepackage{booktabs} % for professional tables

\usepackage{hyperref}
\usepackage{pifont} 

\usepackage[preprint]{icml2026}
\usepackage{amsmath}
\usepackage{amssymb}
\usepackage{mathtools}
\usepackage{amsthm}

\usepackage[capitalize,noabbrev]{cleveref}

\theoremstyle{plain}
\newtheorem{theorem}{Theorem}[section]

\newtheorem{lemma}[theorem]{Lemma}
\newtheorem{corollary}[theorem]{Corollary}
\theoremstyle{definition}

\newtheorem{assumption}[theorem]{Assumption}
\theoremstyle{remark}
\newtheorem{remark}[theorem]{Remark}

\usepackage[textsize=tiny]{todonotes}

\begin{document}

\twocolumn[
  \icmltitle{Delay-Independent Constant Stepsizes Suffice for Pure Asynchronous SGD}



  \icmlsetsymbol{equal}{*}

  \begin{icmlauthorlist}
    \icmlauthor{Pengyu Zhu}{sustech}
    \icmlauthor{Xuyang Wu}{sustech}
  \end{icmlauthorlist}

  \icmlaffiliation{sustech}{School of Automation and Intelligent Manufacturing, Southern University of Science and Technology, Shenzhen, Guangdong, China}

  \icmlcorrespondingauthor{Xuyang Wu}{wuxy6@sustech.edu.cn}

  \icmlkeywords{Asynchronous SGD, Distributed Optimization, Machine Learning, Constant Stepsize}

  \vskip 0.3in
]



\printAffiliationsAndNotice{}  % no special notice (required even if empty)

\begin{abstract}
The asynchronous stochastic gradient descent (ASGD) algorithm allows workers to compute gradients in parallel without waiting for synchronization, but the resulting gradient delays pose a fundamental challenge to convergence. To address this challenge, existing approaches typically employ delay-dependent stepsizes or modify the update rule to mitigate the effects of stale gradients. In this paper, we show that ASGD in its simplest form, known as Pure ASGD, admits convergence guarantees with a delay-independent constant stepsize for smooth non-convex optimization, without requiring bounded delays or bounded gradients. Moreover, we establish that this simplicity comes at no cost in oracle complexity, matching the best-known guarantees of delay-adaptive ASGD. Our analysis builds on a novel path inequality for controlling delayed-gradient errors and an auxiliary sequence for decoupling these errors from stochastic noise. We further show that Pure ASGD with worker-specific constant stepsizes achieves optimal time complexity under fixed computation times without discarding stale gradients, and derive a unified convergence guarantee for ASGD variants with diverse assignment and aggregation policies.
\end{abstract}

\section{Introduction}
\begin{figure}
  \centering
  \includegraphics[width=\linewidth]{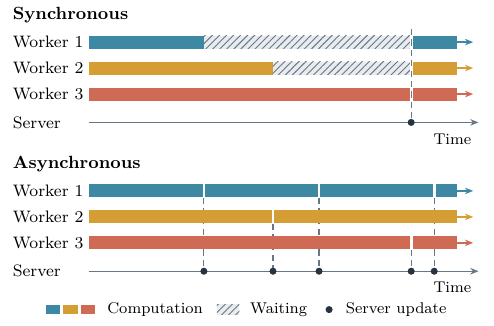}
  \caption{Execution of synchronous and asynchronous methods.}
  \label{fig:synchronous-asynchronous}
\end{figure}

Distributed (stochastic) gradient descent methods can accelerate the training of large-scale machine learning models by allowing multiple workers to compute gradients in parallel~\citep{tsitsiklis_DistributedAsynchronousDeterministic_1986,li_ScalingDistributedMachine_2014,bottou_OptimizationMethodsLargescale_2018,joshi_OptimizationAlgorithmsDistributed_2023}.
Compared with synchronous methods, asynchronous methods can avoid the waiting time for synchronization and achieve better resource utilization~\citep{lian_AsynchronousParallelStochastic_2015,koloskova_SharperConvergenceGuarantees_2022,mishchenko_AsynchronousSGDBeats_2022}, see Figure~\ref{fig:synchronous-asynchronous}.
However, the gradients used in asynchronous methods may be computed at outdated parameters, which can introduce additional errors and pose challenges to convergence analysis.

Controlling delayed-gradient errors has been a central challenge in asynchronous stochastic gradient descent (ASGD), even for its simplest form, known as \emph{Pure ASGD}, where the server updates immediately upon receiving each gradient and assigns a new gradient computation at the updated iterate to that worker (see Algorithm~\ref{alg:standard-asgd}).
To mitigate the effects of delayed gradients, prior studies typically employ delay-dependent stepsizes~\citep{lian_AsynchronousParallelStochastic_2015,koloskova_SharperConvergenceGuarantees_2022,mishchenko_AsynchronousSGDBeats_2022} or modify the update rule~\citep{cohen_AsynchronousStochasticOptimization_2021,erickson_ClippingMakesDistributed_2026,dahan_BringingOrderAsynchronous_2026}.
Without either mechanism, existing convergence guarantees instead require bounded gradients~\citep{koloskova_SharperConvergenceGuarantees_2022,mishchenko_AsynchronousSGDBeats_2022,islamov_AsGradSharpUnified_2024}.
This raises our first question.

\textbf{Q1.} \emph{Can Pure ASGD converge with a delay-independent constant stepsize without assuming bounded gradients?}

Even if such convergence can be established, a natural concern is whether this simplicity comes at the cost of a worse oracle complexity.
For smooth non-convex objectives, delay-adaptive ASGD achieves the best-known oracle complexity of
$
  \mathcal O\left(
    \frac{W}{\varepsilon}+\frac{\sigma^2}{\varepsilon^2}
  \right)
$
for finding an $\varepsilon$-stationary point under arbitrary data-independent delays~\citep{koloskova_SharperConvergenceGuarantees_2022,mishchenko_AsynchronousSGDBeats_2022}, where $W$ is the number of workers and $\sigma^2$ is an upper bound on the variance of stochastic gradients.
This leads to our second question.

\textbf{Q2.} \emph{Can Pure ASGD with a delay-independent constant stepsize match this best-known oracle complexity?}

\subsection{Contributions}

We answer both questions affirmatively and summarize our main contributions below:

\textbf{Constant-stepsize Pure ASGD.}
We prove that unmodified Pure ASGD with a delay-independent constant stepsize converges without the bounded-gradient assumption, matching the best-known $\mathcal O(\frac{W}{\varepsilon}+\frac{\sigma^2}{\varepsilon^2})$ oracle complexity~\citep{koloskova_SharperConvergenceGuarantees_2022,mishchenko_AsynchronousSGDBeats_2022}.
This guarantee holds even for arbitrarily large delays.

\textbf{Novel analysis techniques.}
We first develop a path inequality that enables us to establish delay-independent constant-stepsize convergence for deterministic asynchronous gradient descent.
In the stochastic setting, matching the best-known oracle complexity of delay-adaptive ASGD poses an additional challenge due to the interaction between stochastic noise and delayed-gradient errors.
We overcome this challenge by constructing an auxiliary sequence that decouples these two sources of error.

\textbf{Optimal time complexity.}
We extend our analysis to allow for worker-specific, delay-independent constant stepsizes.
By tailoring these stepsizes to worker speeds, Pure ASGD achieves optimal time complexity under fixed computation times~\citep{tyurin_OptimalTimeComplexities_2023,maranjyan_RingmasterASGDFirst_2025} without discarding gradients or deactivating slow workers.

\textbf{ASGD variants.}
We establish a unified convergence guarantee under delay-independent constant stepsizes for a broad class of ASGD variants with different worker-assignment and gradient-aggregation policies.
Examples include Pure ASGD, Random ASGD, Shuffled ASGD, $K$-async SGD, $K$-batch-async SGD, and Random ASGD with waiting~\citep{dutta_SlowStaleGradients_2021,nguyen_FederatedLearningBuffered_2022,islamov_AsGradSharpUnified_2024}.

\subsection{Related Work}
A central challenge in the analysis of ASGD is controlling the effects of delayed gradients on convergence.
% We first review how existing studies address this challenge in Pure ASGD and ASGD with modified updates, and then discuss related work on assignment and aggregation policies, asynchronous mini-batch methods, and time complexity.

\paragraph{Pure ASGD.}
Existing convergence analyses of Pure ASGD largely rely on delay-dependent stepsizes.
Early studies typically impose restrictions on constant stepsizes that depend on a fixed delay or an upper bound on the delays~\citep{lian_AsynchronousParallelStochastic_2015,stich_ErrorfeedbackFrameworkSGD_2020,arjevani_TightConvergenceAnalysis_2020}.
More recently, \citet{koloskova_SharperConvergenceGuarantees_2022} and \citet{mishchenko_AsynchronousSGDBeats_2022} achieve the best-known oracle complexity of $\mathcal O(\frac{W}{\varepsilon}+\frac{\sigma^2}{\varepsilon^2})$ by adapting the stepsize to the actual delay of each gradient.
For delay-independent constant stepsizes, however, existing analyses require an additional bounded-gradient assumption and incur extra complexity terms depending on the gradient bound $G$~\citep{koloskova_SharperConvergenceGuarantees_2022,mishchenko_AsynchronousSGDBeats_2022,islamov_AsGradSharpUnified_2024}.

\paragraph{ASGD with Modified Updates.}
Several works relax delay dependence by modifying how stale gradients update the model, including filtering gradients by parameter distance or delay thresholds~\citep{cohen_AsynchronousStochasticOptimization_2021,feyzmahdavian_AsynchronousIterationsOptimization_2023} and applying gradient clipping to obtain constant-stepsize convergence under arbitrary delays~\citep{erickson_ClippingMakesDistributed_2026}.
Building on ordered momentum~\citep{shi_OrderedMomentumAsynchronous_2024}, \citet{dahan_BringingOrderAsynchronous_2026} pair a delay-independent constant stepsize with delay-dependent momentum weights and achieve $\mathcal O(\frac{W}{\varepsilon}+\frac{\sigma^2}{\varepsilon^2})$ oracle complexity under data-independent delays without bounded delays or gradients.
However, these approaches introduce extra algorithmic mechanisms or hyperparameters beyond Pure ASGD.

\paragraph{Assignment and Aggregation Policies in ASGD.}
Beyond modifying how stale gradients are used in each update, another line of work explores different worker-assignment and gradient-aggregation policies in ASGD.
For example, waiting-based and buffered aggregation schemes collect multiple gradients or client updates before updating the model~\citep{dutta_SlowStaleGradients_2021,nguyen_FederatedLearningBuffered_2022}.
Worker-assignment policies include uniform sampling, random permutations, and nonuniform sampling~\citep{islamov_AsGradSharpUnified_2024,leconte_QueuingDynamicsAsynchronous_2024}.However, existing constant-stepsize analyses of these variants typically rely on either delay-dependent stepsizes or bounded gradients.

\paragraph{Asynchronous Mini-Batch Methods and Time Complexity.}
Unlike methods that incorporate stale gradients into updates, asynchronous mini-batch methods collect gradients asynchronously but aggregate only those computed at the current iterate while discarding stale ones.
\citet{tyurin_OptimalTimeComplexities_2023} adopt this strategy to achieve optimal time complexity for non-convex objectives under a fixed computation model, and \citet{attia_FasterStochasticOptimization_2025} further investigate asynchronous mini-batch methods with adaptive batch sizes, obtaining a convergence guarantee depending on delay quantiles.
More broadly, a recent line of work studies optimal wall-clock time complexity under fixed and arbitrary dynamic computation models, covering both synchronous and asynchronous methods~\citep{tyurin_ShadowheartSGDDistributed_2024,tyurinTightTimeComplexities2025,maranjyan_RingmasterASGDFirst_2025,maranjyanRingleaderASGDFirst2026}.

\paragraph{Summary.}
Prior work leaves open whether Pure ASGD can converge with a delay-independent constant stepsize without assuming bounded gradients.
We answer this question affirmatively and further show that such a stepsize suffices to match the best-known oracle complexity of delay-adaptive ASGD.
Additional related work is discussed in Appendix~\ref{app:related-background}.

\section{Problem Setting and Assumptions}
\label{sec:problem-setting}

\paragraph{Optimization Problem.}
Let $\|\cdot\|$ denote the Euclidean norm.
We consider the stochastic optimization problem
\begin{equation}
  \label{eq:problem}
  \min_{x\in\mathbb{R}^d} F(x)
  = \mathbb{E}_{\xi\sim\mathcal{D}}[f(x;\xi)],
\end{equation}
where $x\in\mathbb{R}^d$ is the model parameter, $\mathcal{D}$ is the data distribution, and $f(x;\xi)$ is the loss on sample $\xi$.
We solve~\eqref{eq:problem} using a parameter-server architecture with a single server and $W$ workers indexed by $i=1,\ldots,W$.
All workers draw samples independently from the same distribution $\mathcal{D}$ (homogeneous setting).

\paragraph{Algorithm and Notation.}
In Pure ASGD (Algorithm~\ref{alg:standard-asgd}; \citealp{mishchenko_AsynchronousSGDBeats_2022,koloskova_SharperConvergenceGuarantees_2022}), all $W$ workers compute gradients in parallel.
On each arrival, the server immediately updates the iterate and sends it back to the worker.
Simultaneous arrivals are processed in a deterministic, data-independent order, e.g., by increasing worker index.
Let $k=0,1,\ldots$ index server updates.
Since multiple workers may evaluate gradients at the same iterate with distinct samples, we index computations by $j=1,2,\ldots$ in assignment order, where computation $j$ uses sample $\xi_j$ at read iterate $x_{r_j}$.
At update $k$, letting $j_k$ be the computation returned by worker $i_k$ and $\tau_k := k - r_{j_k}$ its delay, Pure ASGD with a constant stepsize $\gamma>0$ updates
\[
  x_{k+1} = x_k - \gamma \nabla f(x_{k-\tau_k}; \xi_{j_k}), \quad k\ge 0.
\]

\begin{algorithm}
  \caption{Pure ASGD with a constant stepsize}
  \label{alg:standard-asgd}
  \begin{algorithmic}[1]
    \REQUIRE Initial point $x_0\in\mathbb R^d$, stepsize $\gamma>0$.
    \STATE The server broadcasts $x_0$ to all $W$ workers.
    \STATE Each worker $i$ computes $\nabla f(x_0;\xi_i)$.\quad $j\gets W$.
    \FOR{$k=0,1,\ldots$}
      \STATE The server receives the next gradient $\nabla f(x_{k-\tau_k};\xi_{j_k})$ from worker $i_k$.
      \STATE $x_{k+1}\gets x_k-\gamma\nabla f(x_{k-\tau_k};\xi_{j_k})$.
      \STATE $j\gets j+1$.\quad The server sends $x_{k+1}$ to worker $i_k$.
      \STATE Worker $i_k$ starts computing $\nabla f(x_{k+1};\xi_j)$.
    \ENDFOR
  \end{algorithmic}
\end{algorithm}

\paragraph{Assumptions.}
We impose standard smoothness and lower boundedness conditions on the objective function and conditional moment assumptions on the stochastic gradients.

\begin{assumption}
  \label{ass:obj-assumption}
  The function $F:\mathbb{R}^d\to\mathbb{R}$ is differentiable, bounded below ($F^* := \inf_{x\in\mathbb{R}^d}F(x)>-\infty$), and $L$-smooth:
  \[
    \|\nabla F(x)-\nabla F(y)\|\le L\|x-y\|,
    \qquad \forall x,y\in\mathbb{R}^d.
  \]
\end{assumption}

For the stochastic gradients, define the filtration
\[
  \mathcal F_k:=\sigma\bigl(
    (x_i)_{0\le i\le k},\;(j_i)_{0\le i\le k},\;(\xi_{j_i})_{0\le i<k}
  \bigr),\quad k\ge0.
\]
Clearly $\mathcal{F}_k\subseteq\mathcal{F}_{k+1}$, and $\tau_k$, $x_k$, $x_{k-\tau_k}$ are $\mathcal{F}_k$-measurable.

\begin{assumption}
  \label{ass:stochastic-assumption}
  For some fixed $\sigma\ge 0$ and all $k\ge 0$,
  \begin{gather*}
    \mathbb{E}[\nabla f(x_{k-\tau_k};\xi_{j_k})\mid\mathcal F_k] = \nabla F(x_{k-\tau_k}), \\
    \mathbb{E}[\|\nabla f(x_{k-\tau_k};\xi_{j_k})-\nabla F(x_{k-\tau_k})\|^2\mid\mathcal F_k] \le \sigma^2.
  \end{gather*}
\end{assumption}

Such conditional moment assumptions are standard in asynchronous optimization~\citep{tsitsiklis_DistributedAsynchronousDeterministic_1986,dutta_SlowStaleGradients_2021} and hold directly for an unbiased bounded-variance oracle under data-independent delays~\citep{cohen_AsynchronousStochasticOptimization_2021,aviv_AsynchronousDistributedLearning_2021,koloskova_SharperConvergenceGuarantees_2022,mishchenko_AsynchronousSGDBeats_2022,dahan_BringingOrderAsynchronous_2026}.

\section{Asynchronous Gradient Descent}
\label{sec:deterministic}
To isolate delayed-gradient errors, we first study the deterministic variant of Algorithm~\ref{alg:standard-asgd}:
\begin{equation}
  \label{eq:det-update}
  x_{k+1} = x_k - \gamma \nabla F(x_{k-\tau_k}), \qquad k\ge 0.
\end{equation}

\subsection{Descent Analysis and the Delay Bottleneck}
\label{sec:det-bottleneck}
Applying the descent lemma under Assumption~\ref{ass:obj-assumption} to \eqref{eq:det-update} and using $\langle a,b\rangle = \frac{1}{2}(\|a\|^2 + \|b\|^2 - \|a-b\|^2)$ yields
\begin{equation}
\begin{aligned}
&F(x_{k+1}) - F(x_k) \\
&\le -\frac{\gamma}{2}\|\nabla F(x_k)\|^2
   - \frac{\gamma}{2}(1-\gamma L)\|\nabla F(x_{k-\tau_k})\|^2 \\
&\qquad + \frac{\gamma}{2}
   \|\nabla F(x_k)-\nabla F(x_{k-\tau_k})\|^2.
\end{aligned}
\label{eq:one-step-descent}
\end{equation}
Summing \eqref{eq:one-step-descent} over $k=0,\dots,N-1$ gives
\begin{equation}
\begin{aligned}
F(x_N) - F(x_0)
&\le -\frac{\gamma}{2}\sum_{k=0}^{N-1}\|\nabla F(x_k)\|^2
   + \frac{\gamma}{2}\sum_{k=0}^{N-1}\|e_k\|^2 \\
&\qquad -\frac{\gamma}{2}(1-\gamma L)\sum_{k=0}^{N-1}\|\nabla F(x_{k-\tau_k})\|^2,
\end{aligned}
\label{eq:sum-descent}
\end{equation}
where $e_k := \nabla F(x_k)-\nabla F(x_{k-\tau_k})$ is the delayed-gradient error.
To establish descent in~\eqref{eq:sum-descent}, existing analyses typically control delayed-gradient errors via the Cauchy--Schwarz inequality~\citep{lian_AsynchronousParallelStochastic_2015,stich_ErrorfeedbackFrameworkSGD_2020,koloskova_SharperConvergenceGuarantees_2022,feyzmahdavian_AsynchronousIterationsOptimization_2023}.
Applying this inequality to the sum of consecutive gradient differences yields
\begin{equation}
  \label{eq:cauchy-schwarz-bound}
  \|e_k\|^2 \le
  \tau_k \sum_{i=k-\tau_k}^{k-1}
  \|\nabla F(x_{i+1})-\nabla F(x_i)\|^2.
\end{equation}
The additional delay factor $\tau_k$ in~\eqref{eq:cauchy-schwarz-bound} is a key bottleneck in this analysis, typically leading to delay-dependent stepsizes or convergence rates.

\subsection{Bounding  Accumulated Delayed-Gradient Error}
\label{sec:path-inequality}

The descent inequality~\eqref{eq:sum-descent} can be written as $F(x_N)-F(x_0)\le E_N-D_N$, where $E_N:=\frac{\gamma}{2}\sum_{k=0}^{N-1}\|e_k\|^2$ is the accumulated error term and $-D_N$ is the sum of the two remaining terms.

To establish convergence with a delay-independent constant stepsize, we seek to bound $E_N$ by the two sums of squared gradient norms in $D_N$ with coefficients independent of the delays.
Our analysis combines two key ingredients.

\begin{figure}
  \centering
  \includegraphics[width=\linewidth]{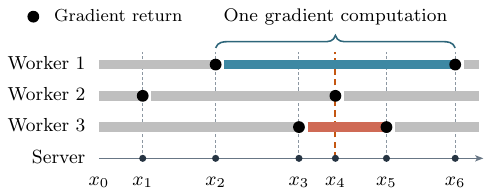}
  \caption{Worker computations and server updates in ASGD with three workers.
    At each server update, at most two other gradient computations are pending.
    Thus, the corresponding gradient increment appears in at most two delayed-gradient errors.
    For example, $d_3$, which corresponds to the update to $x_4$ marked by the orange dashed line, appears only in $e_4$ and $e_5$.}
  \label{fig:source_of_delayed_error}
\end{figure}

\paragraph{Finite-concurrency counting property.}
The delayed-gradient error $e_k$ can be decomposed into gradient increments:
\begin{equation}
  \label{eq:gradient-increments}
  e_k = \sum_{i=k-\tau_k}^{k-1} d_i,
  \qquad
  d_i := \nabla F(x_{i+1})-\nabla F(x_i).
\end{equation}
As shown in Figure~\ref{fig:source_of_delayed_error}, $d_i$ appears in $e_k$ only if the gradient used at iteration $k$ was pending at server update $i$.
Since at most $\tau_C-1$ other computations are pending at each update, each $d_i$ occurs in at most $\tau_C-1$ errors, where $\tau_C\le W$ denotes the maximum concurrency.
Specifically, for any nonnegative sequence $\{a_i\}_{i\ge 0}$, we have
\begin{equation}
  \label{eq:counting-property}
  \sum_{k=0}^{N-1}\sum_{i=k-\tau_k}^{k-1} a_i
  \le (\tau_C-1)\sum_{i=0}^{N-2} a_i.
\end{equation}

A similar counting property was previously used by \citet[Appendix~A.3.1]{koloskova_SharperConvergenceGuarantees_2022} to bound the iterate differences $x_k-x_{k-\tau_k}$.
This enabled them to improve the delay dependence in the constant-stepsize oracle complexity from $\tau_{\max}$ to $\sqrt{\tau_C\tau_{\max}}$.
However, as in~\eqref{eq:cauchy-schwarz-bound}, their analysis introduces an additional factor $\tau_k$ multiplying the inner sum on the left-hand side of~\eqref{eq:counting-property}, leading to a stepsize restriction that still depends on $\tau_{\max}$.

In Pure ASGD, each worker has exactly one pending computation before each update, so $\tau_C=W$.

\paragraph{A delay-independent path inequality.}
The factor $\tau_k$ in~\eqref{eq:cauchy-schwarz-bound}
is sharp for general paths, since equality holds when
all gradient increments are identical and nonzero.
The challenge, therefore, is to derive an alternative bound
that avoids this factor while preserving the structure
required by the counting property~\eqref{eq:counting-property}.
Specifically, we seek an upper bound of the form
\begin{equation}
  \label{eq:local-error-decomposition}
  \|e_k\|^2 \le \sum_{i=k-\tau_k}^{k-1} a_i,
\end{equation}
where each $a_i\ge 0$ depends only on $\nabla F(x_i)$
and $\nabla F(x_{i+1})$.
To overcome this challenge, we establish the following path inequality.

\begin{lemma}
  \label{lem:path}
  For any vectors $v_0,v_1,\ldots,v_m\in\mathbb R^d$,
  \[
    \|v_m-v_0\|^2 \le 2\sum_{i=0}^{m-1}\|v_{i+1}-v_i\|\bigl(\|v_{i+1}\|+\|v_i\|\bigr).
  \]
\end{lemma}
\begin{proof}
  See Appendix~\ref{pf:path-inequality}.
\end{proof}

Applying Lemma~\ref{lem:path} to $\{\nabla F(x_i)\}_{i=k-\tau_k}^{k}$ gives~\eqref{eq:local-error-decomposition} with
\[
  a_i = 2\|d_i\|\bigl(\|\nabla F(x_{i+1})\|+\|\nabla F(x_i)\|\bigr).
\]
Summing~\eqref{eq:local-error-decomposition} over $k$ and applying~\eqref{eq:counting-property} gives the following bound on the error term in~\eqref{eq:sum-descent},
\[
  \frac{\gamma}{2}\sum_{k=0}^{N-1}\|e_k\|^2
  \le \frac{\gamma(W-1)}{2}\sum_{i=0}^{N-2}a_i.
\]
Moreover, by $L$-smoothness and~\eqref{eq:det-update},
\[
  \|d_i\| \le L\|x_{i+1}-x_i\| = \gamma L\|\nabla F(x_{i-\tau_i})\|.
\]
Applying this estimate and Young's inequality to the two products in each $a_i$, we obtain for any $c>0$
\begin{equation}
  \label{eq:accumulated-error-bound}
  \begin{aligned}
    E_N &\le \gamma^2 L(W-1)\biggl(
      \frac{1}{c}\sum_{k=0}^{N-1}\|\nabla F(x_k)\|^2\\
    &\qquad\qquad {}+ c\sum_{k=0}^{N-1}\|\nabla F(x_{k-\tau_k})\|^2
    \biggr).
  \end{aligned}
\end{equation}
The bound in~\eqref{eq:accumulated-error-bound} involves the same two sums of squared gradient norms as $D_N$, with coefficients independent of the delays.
This allows us to absorb the bound into $D_N$ by choosing a suitable delay-independent constant stepsize.

\begin{figure}
  \centering
  \includegraphics[width=\linewidth]{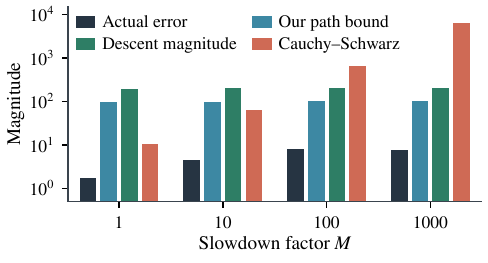}
  \caption{Pure ASGD with exact gradients on~\eqref{eq:test-objective}.
    We set $W=8$, $N=35000$, and $\gamma=\gamma_{\max}$ under \emph{Slow}~$\times M$.
    Each group shows $E_N$, $B_{\mathrm{path}}$, $D_N$, and $B_{\mathrm{CS}}$ in that order.
    From left to right, the observed maximum delays $\tau_{\max}$ are $11$, $68$, $661$, and $6420$.}
  \label{fig:det-error-bounds}
\end{figure}

\paragraph{Comparison of error bounds.}
Any upper bound on $E_N$ below $D_N$ guarantees $F(x_N)<F(x_0)$.
We compare our path bound $B_{\mathrm{path}}$ from~\eqref{eq:accumulated-error-bound} with a Cauchy--Schwarz bound $B_{\mathrm{CS}}$ based on the analysis of \citet{koloskova_SharperConvergenceGuarantees_2022} (see Appendix~\ref{app:exact-gradients}).
We consider the deterministic update~\eqref{eq:det-update} with $\gamma=\gamma_{\max}$, where $\gamma_{\max}$ will be specified in Theorem~\ref{thm:deterministic-convergence}.
We use the following smooth non-convex objective with unbounded gradients
\begin{equation}
  \label{eq:test-objective}
  F(x) = \sum_{r=1}^{d}\frac{(x_r^2 - 1)^2}{1 + x_r^2}
         + \frac{1}{4}\sum_{r=1}^{d-1}(x_{r+1} - x_r)^2,
\end{equation}
where $d=100$ and $x_r$ is the $r$-th coordinate of $x$.
To vary the delays, we sample the duration of each gradient computation from $\mathrm{Unif}[0.9,1.1]$ for three quarters of the workers and from $M\cdot\mathrm{Unif}[0.9,1.1]$ for the remaining quarter.
We refer to this setting as \emph{Slow}~$\times M$.
Figure~\ref{fig:det-error-bounds} shows that $E_N\le B_{\mathrm{path}}<D_N$ for all four values of $M$.
As $M$ increases, however, $B_{\mathrm{CS}}$ eventually exceeds $D_N$ and thus fails to guarantee descent at the same delay-independent stepsize.

\subsection{Constant-Stepsize Convergence}
\label{sec:det-convergence}
Combining~\eqref{eq:sum-descent} and~\eqref{eq:accumulated-error-bound} yields the following convergence guarantee.

\begin{theorem}
  \label{thm:deterministic-convergence}
  Suppose that Assumption~\ref{ass:obj-assumption} holds.
  Let $\{x_k\}_{k\ge 0}$ be generated by~\eqref{eq:det-update} with a constant stepsize
  \[
    0<\gamma\le\gamma_{\max}:=
    \frac{1}{L\bigl(1+\sqrt{1+16(W-1)^2}\bigr)}.
  \]
  Then $\lim_{k\to\infty}\|\nabla F(x_k)\|=0$ and, for every $N\ge 1$,
  \[
    \frac{1}{N}\sum_{k=0}^{N-1}\|\nabla F(x_k)\|^2
    \le \frac{4\Delta_0}{\gamma N},
  \]
  where $\Delta_0:=F(x_0)-F^*$ is the initial optimality gap.
\end{theorem}
\begin{proof}
  See Appendix~\ref{pf:deterministic-convergence}.
\end{proof}

The stepsize $\gamma_{\max}$ and the corresponding $\mathcal O(\frac{WL\Delta_0}{N})$ rate are independent of the delays.

\begin{remark}
\label{rmk:stepsize-sharpness}
The stepsize bound in Theorem~\ref{thm:deterministic-convergence} is tight up to a constant factor.
Consider $F(x)=\frac{L}{2}x^2$.
Suppose all $W$ workers have the same fixed computation time.
The server processes simultaneously returned gradients in the order $1,\ldots,W$.
For any $x_0\neq 0$, convergence requires $\gamma<\frac{2}{WL}$.
We further verify this scaling numerically on the non-convex objective~\eqref{eq:test-objective}.
See Appendix~\ref{pf:stepsize-sharpness} for the proof and experimental details.
\end{remark}

\section{Asynchronous Stochastic Gradient Descent}
\label{sec:stochastic}
We now turn to the stochastic setting.
For notational simplicity, let $\zeta_j := \nabla f(x_{r_j};\xi_j) - \nabla F(x_{r_j})$ denote the stochastic noise of the $j$-th gradient computation.

\subsection{Variance Control via an Auxiliary Sequence}
\label{sec:variance-control}
Under Assumptions~\ref{ass:obj-assumption} and~\ref{ass:stochastic-assumption}, the analogue of~\eqref{eq:sum-descent} in the stochastic setting is
\begin{equation}
  \label{eq:stochastic-sum-descent}
  \mathbb E[F(x_N)]-F(x_0)
  \le \mathbb E[E_N-D_N]+\frac{N\gamma^2L\sigma^2}{2},
\end{equation}
where $E_N$ and $D_N$ are as in Section~\ref{sec:path-inequality}.
For standard SGD, $E_N=0$, and the only variance term is $\frac{N\gamma^2L\sigma^2}{2}$.
With delays, however, bounding $\mathbb E[E_N]$ introduces an additional variance term.

Following the analysis in Section~\ref{sec:path-inequality}, we can bound the gradient increment $d_i$ using $L$-smoothness,
\[
  \|d_i\|\le L\|x_{i+1}-x_i\|
  =\gamma L\|\nabla F(x_{i-\tau_i})+\zeta_{j_i}\|.
\]
Since each $d_i$ appears in at most $W-1$ delayed-gradient errors, the variance of $\zeta_{j_i}$ can be counted up to $W-1$ times.
The resulting variance term in the descent bound is $\mathcal O(NW\gamma^2L\sigma^2)$ (see Appendix~\ref{app:direct-stochastic-complexity} for details).

Delay-adaptive ASGD avoids this extra factor of $W$ by using smaller stepsizes for gradients with large delays~\citep{koloskova_SharperConvergenceGuarantees_2022,mishchenko_AsynchronousSGDBeats_2022}.
However, this strategy is incompatible with a constant stepsize.

\paragraph{An auxiliary sequence.}
To offset the effect of repeated counting, we seek a tighter bound on the contribution of $\zeta_{j_i}$ to each delayed-gradient error involving $d_i$.
For each gradient computation $j$, we therefore construct an auxiliary sequence $\{y_{i,j}\}_{i\geq r_j}$ starting at its read iterate $x_{r_j}$ and satisfying
\begin{equation}
  \label{eq:auxiliary-sequence}
  \begin{aligned}
    y_{i,j} &= x_i+\delta_{i,j}, \qquad \delta_{r_j,j}=0,\\
    \delta_{i+1,j} &= (1-L\gamma)\delta_{i,j}+\gamma\zeta_{j_i}, \qquad i\ge r_j.
  \end{aligned}
\end{equation}
By~\eqref{eq:auxiliary-sequence}, the increment $\delta_{i+1,j}-\delta_{i,j}$ contains the term $+\gamma\zeta_{j_i}$, which cancels the noise term $-\gamma\zeta_{j_i}$ in $x_{i+1}-x_i$. Thus,
\[
  \begin{aligned}
    y_{i+1,j}-y_{i,j}
    &=(x_{i+1}-x_i)+(\delta_{i+1,j}-\delta_{i,j})\\
    &=-\gamma\nabla F(x_{i-\tau_i})-L\gamma\delta_{i,j}.
  \end{aligned}
\]
For $j=j_k$, we have $y_{r_j,j}=x_{k-\tau_k}$. By $L$-smoothness,
\[
  \|e_k\|\le
  \|\nabla F(y_{k,j})-\nabla F(y_{r_j,j})\|+L\|\delta_{k,j}\|.
\]
Applying Lemma~\ref{lem:path} along the auxiliary path and using the contraction in~\eqref{eq:auxiliary-sequence} yields an additional factor of $\gamma L$ in the variance bound.
Specifically, for $0<\gamma\leq\frac{1}{8WL}$, we obtain
\begin{equation}
  \label{eq:auxiliary-descent-bound}
  \begin{aligned}
    \mathbb E[F(x_N)]-F(x_0)
    \le{}&-\frac{1}{2}\mathbb E[D_N]+\frac{N\gamma^2L\sigma^2}{2}\\
    &+4N\gamma^3L^2(W-1)\sigma^2.
  \end{aligned}
\end{equation}
The factor $\gamma L$ offsets the effect of repeated counting, so the two variance terms sum to at most $N\gamma^2L\sigma^2$.
See Appendix~\ref{pf:stochastic-convergence} for details.

\subsection{Convergence Rate and Oracle Complexity}
\label{sec:oracle-complexity}
Using $F(x_N)\ge F^*$ in~\eqref{eq:auxiliary-descent-bound} gives the following result.

\begin{theorem}
  \label{thm:stochastic-convergence}
  Suppose that Assumptions~\ref{ass:obj-assumption} and~\ref{ass:stochastic-assumption} hold.
  Let $\{x_k\}_{k\ge 0}$ be generated by Algorithm~\ref{alg:standard-asgd} with a constant stepsize
  $
    0<\gamma\le\gamma_{\max}:=\frac{1}{8WL}.
  $
  Then, for any $N\ge 1$, we have
  \[
    \frac{1}{N}\sum_{k=0}^{N-1}\mathbb E\|\nabla F(x_k)\|^2
    \le \frac{4\Delta_0}{\gamma N}+4\gamma L\sigma^2,
  \]
  where $\Delta_0:=F(x_0)-F^*$.
\end{theorem}
\begin{proof}
  See Appendix~\ref{pf:stochastic-convergence}.
\end{proof}

Theorem~\ref{thm:stochastic-convergence} answers \textbf{Q1} affirmatively. We next derive the corresponding oracle complexity.

\begin{corollary}
  \label{cor:stochastic-complexity}
  Suppose that the assumptions of Theorem~\ref{thm:stochastic-convergence} hold. For any $\varepsilon>0$, choose
  $
    \gamma=\min\left\{\frac{1}{8WL},\,\frac{\varepsilon}{8L\sigma^2}\right\},
  $
  where the second term is omitted if $\sigma=0$.
  To achieve
  \[
    \frac{1}{N}\sum_{k=0}^{N-1}\mathbb E\|\nabla F(x_k)\|^2
    \le \varepsilon,
  \]
  Algorithm~\ref{alg:standard-asgd} requires
  $
    \mathcal O\!\left(\frac{W}{\varepsilon}+\frac{\sigma^2}{\varepsilon^2}\right)
  $
  oracle calls, where $L$ and $\Delta_0$ are treated as constants.
\end{corollary}

Corollary~\ref{cor:stochastic-complexity} answers \textbf{Q2} by showing that Pure ASGD matches the best-known oracle complexity of delay-adaptive ASGD~\citep{koloskova_SharperConvergenceGuarantees_2022,mishchenko_AsynchronousSGDBeats_2022}.

\subsection{Optimal Time Complexity}
\label{sec:pending-weight}
\citet{tyurin_OptimalTimeComplexities_2023} showed that the time complexity bound derived from existing convergence guarantees for Pure ASGD could be suboptimal when workers differ in computational speed.
They suggested that the participation of slow workers might explain this gap.
\citet{maranjyan_RingmasterASGDFirst_2025} further highlight the importance of discarding gradients with large delays in achieving optimal time complexity.
They propose Naive Optimal ASGD, which uses only a suitably chosen subset of the fastest workers, and Ringmaster ASGD, which keeps all workers active but discards gradients with large delays.
These observations raise the question of whether the participation of slow workers poses an inherent obstacle to achieving optimal time complexity with Pure ASGD.

Our preceding convergence analysis offers a complementary perspective on the effect of slow workers.
Theorem~\ref{thm:stochastic-convergence} shows that, for a fixed number of workers $W$, the upper bound $\frac{1}{8WL}$ on the shared stepsize remains unchanged regardless of how large the gradient delays are.
However, adding a very slow worker barely increases the overall gradient computation rate but lowers the stepsize bound for all workers.
This observation motivates us to allow each worker to use its own delay-independent constant stepsize.

\paragraph{Worker-Specific Stepsizes.}
We assign each worker $i$ a constant stepsize $\gamma_i>0$ and replace only Line~5 of Algorithm~\ref{alg:standard-asgd} with
\begin{equation}
  \label{eq:worker-weighted-asgd}
  x_{k+1} = x_k - \gamma_{i_k}\nabla f(x_{k-\tau_k};\xi_{j_k}), \qquad k=0,1,\ldots.
\end{equation}

With a shared stepsize, the condition $W\gamma\leq\frac{1}{8L}$ in Theorem~\ref{thm:stochastic-convergence} can be interpreted as allocating a total stepsize budget of $\frac{1}{8L}$ equally among all workers.
With worker-specific stepsizes, the following theorem shows that it suffices to keep the sum of the stepsizes within the same budget.

\begin{theorem}
\label{thm:weighted-pending}
Suppose that Assumptions~\ref{ass:obj-assumption} and~\ref{ass:stochastic-assumption} hold.
Let $\{x_k\}_{k\ge 0}$ be generated by Algorithm~\ref{alg:standard-asgd} with update rule~\eqref{eq:worker-weighted-asgd} and worker-specific constant stepsizes satisfying
\begin{equation}
  \label{eq:pending-weight-budget}
  \sum_{i=1}^W \gamma_i \le \frac{1}{8L}.
\end{equation}
Then, for any $N\ge 1$, we have
\[
  \mathbb E\!\left[\sum_{k=0}^{N-1}\gamma_{i_k}\|\nabla F(x_k)\|^2\right]
  \le 4\Delta_0 + 4L\sigma^2\sum_{k=0}^{N-1}\mathbb E[\gamma_{i_k}^2],
\]
where $\Delta_0:=F(x_0)-F^*$.
\end{theorem}
\begin{proof}
See Appendix~\ref{pf:weighted-pending}.
\end{proof}

Since~\eqref{eq:pending-weight-budget} constrains only the sum of the stepsizes, we can tailor individual stepsizes to worker speeds.

Consider the fixed computation model of~\citet{tyurin_OptimalTimeComplexities_2023}, where worker $i$ takes time $h_i$ per gradient evaluation and $0<h_1\leq\cdots\leq h_W$.
\citet{maranjyan_RingmasterASGDFirst_2025} show that ASGD achieves optimal time complexity for finding an $\varepsilon$-stationary point using only the $m_*$ fastest workers, where
\[
  m_* \in \arg\min_{1\le m\le W}
  \frac{m+\frac{\sigma^2}{\varepsilon}}{\sum_{i=1}^m \frac{1}{h_i}}.
\]
We use $m_*$ to allocate the stepsize budget across all $W$ workers.
To exploit the computational advantage of the $m_*$ fastest workers, we assign each a weight of order $\frac{1}{m_*}$ and keep all other weights positive.
Specifically, we set
\begin{equation}
  \label{eq:positive-mixture-weights}
  \alpha_i :=
  \begin{cases}
    \displaystyle\frac{1}{2W}+\frac{1}{2m_*}, & i\le m_*,\\[6pt]
    \displaystyle\frac{1}{2W}, & i>m_*.
  \end{cases}
\end{equation}

\begin{corollary}
\label{cor:fixed-speed-time}
Suppose the assumptions of Theorem~\ref{thm:weighted-pending} hold.
For any $\varepsilon\in(0,2L\Delta_0]$, set $\gamma_i=\gamma\alpha_i$ in~\eqref{eq:worker-weighted-asgd}, with $\alpha_i$ given by~\eqref{eq:positive-mixture-weights} and
$
  \gamma = \min\left\{\frac{1}{8L},\,\frac{\varepsilon m_*}{8L\sigma^2}\right\}.
$
If $\sigma=0$, take $\gamma=\frac{1}{8L}$.
Let $N(T)$ denote the number of updates completed by time $T$ and define the cumulative weight $S(T):=\sum_{k=0}^{N(T)-1}\alpha_{i_k}$.
Then achieving
\[
  \frac{1}{S(T)}\sum_{k=0}^{N(T)-1}
  \alpha_{i_k}\mathbb E\|\nabla F(x_k)\|^2 \le \varepsilon
\]
requires at most
\[
  T = \mathcal O\!\left(
    \frac{L\Delta_0}{\varepsilon}
    \min_{1\le m\le W}
    \frac{m+\frac{\sigma^2}{\varepsilon}}
         {\sum_{i=1}^m\frac{1}{h_i}}
  \right)
\]
units of time.
\end{corollary}
\begin{proof}
See Appendix~\ref{pf:fixed-speed-time}.
\end{proof}

The upper bound in Corollary~\ref{cor:fixed-speed-time} matches the known lower bound for finding an $\varepsilon$-stationary point under fixed computation times~\citep{tyurin_OptimalTimeComplexities_2023,maranjyan_RingmasterASGDFirst_2025}.
This shows that neither discarding stale gradients nor deactivating slow workers is necessary for achieving optimal time complexity.

\subsection{Unified Convergence Guarantee for ASGD Variants}
\label{sec:extensions}
We next ask whether the convergence guarantee in Section~\ref{sec:oracle-complexity} extends to ASGD variants with different worker-assignment and gradient-aggregation policies~\citep{dutta_SlowStaleGradients_2021,nguyen_FederatedLearningBuffered_2022,islamov_AsGradSharpUnified_2024}.
To analyze these variants in a unified manner, we consider the general formulation in Algorithm~\ref{alg:variants-of-standard-asgd}.
The server updates the model using the average of $K$ gradients.
The assignment policy determines when new gradient computations are assigned and which workers receive them.

Follow the conventions of Section~\ref{sec:problem-setting}, let $j_{k,b}$ and $i_{k,b}$ denote the computation and worker indices of the $b$-th gradient received in batch $k$, let $\tau_{k,b}:=k-r_{j_{k,b}}$ denote its delay.

\begin{algorithm}
  \caption{Variants of Pure ASGD}
  \label{alg:variants-of-standard-asgd}
  \begin{algorithmic}[1]
    \REQUIRE Initial point $x_0\in\mathbb R^d$, stepsize $\gamma>0$, batch size $1\le K\le W$.
    \STATE The server broadcasts $x_0$ to all $W$ workers.
    \STATE Each worker $i$ computes $\nabla f(x_0;\xi_i)$.\quad $j\gets W$.
    \FOR{$k=0,1,\ldots$}
      \FOR{$b=1,\ldots,K$}
        \STATE The server receives $\nabla f(x_{k-\tau_{k,b}};\xi_{j_{k,b}})$ from worker $i_{k,b}$.
        \IF{$b<K$ and in-batch restart is enabled}
          \STATE $j\gets j+1$.\quad The server assigns worker $i_{k,b}$ to compute $\nabla f(x_k;\xi_j)$.
        \ENDIF
      \ENDFOR
      \STATE $x_{k+1}\gets x_k-\frac{\gamma}{K}\sum_{b=1}^{K}\nabla f(x_{k-\tau_{k,b}};\xi_{j_{k,b}})$.
      \STATE The server selects $\mathcal I_k\subseteq\{1,\ldots,W\}$ with $|\mathcal I_k|=1$ if in-batch restart is enabled and $|\mathcal I_k|=K$ otherwise.
      \FOR{$i\in\mathcal I_k$ in increasing order}
        \STATE $j\gets j+1$.
        \STATE The server assigns worker $i$ to compute $\nabla f(x_{k+1};\xi_j)$.
      \ENDFOR
    \ENDFOR
  \end{algorithmic}
\end{algorithm}

\begin{figure*}[t]
  \centering
  \begin{subfigure}{0.328\linewidth}
    \centering
    \includegraphics[width=\linewidth]{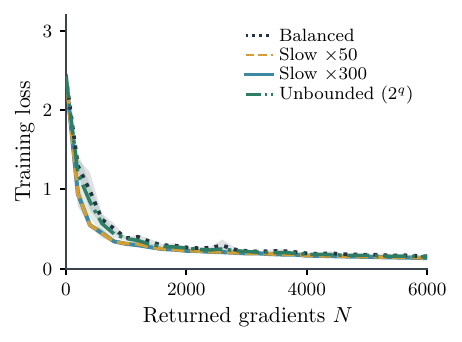}
    \subcaption{Delay independence}
    \label{fig:exp-mlp-regimes}
  \end{subfigure}\hfill
  \begin{subfigure}{0.328\linewidth}
    \centering
    \includegraphics[width=\linewidth]{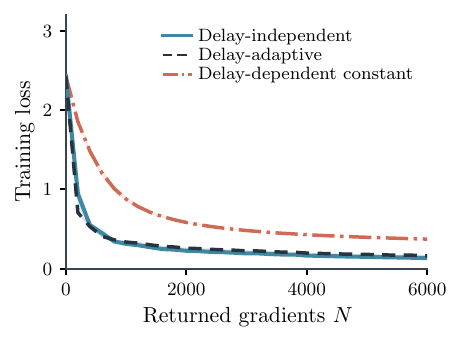}
    \subcaption{Oracle efficiency}
    \label{fig:exp-mlp-rules}
  \end{subfigure}\hfill
  \begin{subfigure}{0.328\linewidth}
    \centering
    \includegraphics[width=\linewidth]{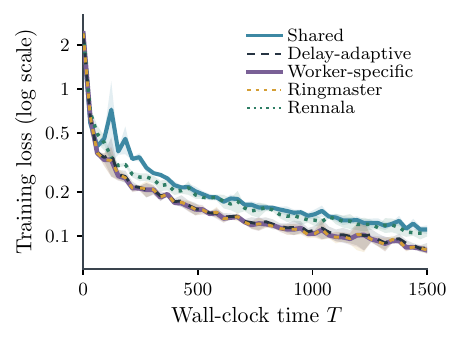}
    \subcaption{Time efficiency}
    \label{fig:exp-mlp-wc}
  \end{subfigure}
  \caption{Training loss of a two-layer MLP on MNIST (mean~$\pm$~std over three independent trials).}
  \label{fig:numerical-experiments}
\end{figure*}

Different choices of $K$ and the worker-assignment policy in Algorithm~\ref{alg:variants-of-standard-asgd} recover a range of ASGD variants.
For example, when $K=1$, setting $\mathcal I_k=\{i_{k,1}\}$ recovers Pure ASGD.
Selecting the next worker uniformly at random or according to a random permutation yields Random ASGD and Shuffled ASGD, respectively.
For $K>1$ without in-batch restarts, setting $\mathcal I_k=\{i_{k,1},\ldots,i_{k,K}\}$ recovers $K$-async SGD (Pure ASGD with waiting), while sampling $K$ workers uniformly without replacement yields Random ASGD with waiting.
Enabling in-batch restarts and setting $\mathcal I_k=\{i_{k,K}\}$ recovers $K$-batch-async SGD.

In Algorithm~\ref{alg:variants-of-standard-asgd}, at most $W-1$ computations remain pending when the $K$-th gradient arrives, regardless of the assignment policy.
Thus, the counting argument in Sections~\ref{sec:path-inequality} and~\ref{sec:variance-control} still applies.

Define the aggregated noise $\bar\zeta_k:=\frac{1}{K}\sum_{b=1}^{K}\zeta_{j_{k,b}}$ and, for $k\ge 0$, the filtration
\[
  \bar{\mathcal F}_k := \sigma\Bigl(
    (x_i)_{0\le i\le k},\;
    (j_{i,b})_{\substack{0\le i\le k\\1\le b\le K}},\;
    (\xi_{j_{i,b}})_{\substack{0\le i<k\\1\le b\le K}}
  \Bigr).
\]
\begin{assumption}
  \label{ass:aggregation}
  There exists $\sigma\ge0$ such that for all $k\ge0$, $\mathbb E[\bar\zeta_k\mid \bar{\mathcal F}_k] = 0$ and $\mathbb E[\|\bar\zeta_k\|^2\mid \bar{\mathcal F}_k] \le \frac{\sigma^2}{K}$.
\end{assumption}

\pagebreak[3]
\begin{samepage}
\begin{theorem}
  \label{thm:aggregation-stochastic-convergence}
  Suppose that Assumptions~\ref{ass:obj-assumption} and~\ref{ass:aggregation} hold.
  Let $\{x_k\}_{k\ge 0}$ be generated by Algorithm~\ref{alg:variants-of-standard-asgd} with a constant stepsize
  $
    0<\gamma\le\gamma_{\max}:=\frac{K}{8WL}.
  $
  Then, for any $N\ge 1$, we have
  \[
    \frac{1}{N}\sum_{k=0}^{N-1}\mathbb E\|\nabla F(x_k)\|^2
    \le \frac{4\Delta_0}{\gamma N}+\frac{4\gamma L\sigma^2}{K},
  \]
  where $\Delta_0:=F(x_0)-F^*$.
\end{theorem}
\end{samepage}
\begin{proof}
  See Appendix~\ref{sec:aggregation-stochastic-convergence}.
\end{proof}

With $K$ times the stepsize in Corollary~\ref{cor:stochastic-complexity}, every variant covered by Theorem~\ref{thm:aggregation-stochastic-convergence} achieves the same oracle complexity
$
  KN=\mathcal O\!\left(\frac{W}{\varepsilon}+\frac{\sigma^2}{\varepsilon^2}\right)
$
without assuming bounded delays or gradients.

Setting $K=1$ and $\mathcal I_k=\{i_{k,1}\}$ recovers Theorem~\ref{thm:stochastic-convergence}, while $K=W$ without in-batch restarts gives synchronous mini-batch SGD with $\gamma_{\max}=\frac{1}{8L}$.
Figure~\ref{fig:appendix-variants} in Appendix~\ref{app:additional-convergence} illustrates the $K$-independent oracle complexity.

\section{Numerical Experiments}
\label{sec:numerical}
To illustrate our theoretical findings, we train a multilayer perceptron (MLP) on MNIST under different delay regimes and stepsize rules.
Appendix~\ref{app:mnist-mlp} provides the experimental details, while Appendix~\ref{app:additional-convergence} presents additional experiments involving a synthetic non-convex objective and regularized logistic regression on MNIST.

\paragraph{Delay Independence.}
To corroborate the delay-independent stepsize guarantee in Theorem~\ref{thm:stochastic-convergence}, we run Pure ASGD under four delay regimes (\emph{Balanced}, \emph{Slow}~$\times 50$, \emph{Slow}~$\times 300$, and \emph{Unbounded}) with $W=16$ and $\gamma_0=0.05$.
\emph{Balanced} corresponds to $M=1$ in the \emph{Slow}~$\times M$ setting of Section~\ref{sec:path-inequality}.
In \emph{Unbounded}, one worker takes $2^q$ time units for its $q$-th gradient ($q\ge 1$), while all others take one unit per gradient.
As shown in Figure~\ref{fig:numerical-experiments}(\subref{fig:exp-mlp-regimes}), the training loss curves remain very similar across all four regimes despite substantial differences in gradient delays.

\paragraph{Oracle Efficiency.}
Corollary~\ref{cor:stochastic-complexity} further shows that a delay-independent constant stepsize incurs no loss in oracle complexity.
Under \emph{Slow}~$\times 300$, we compare how training loss varies with the number $N$ of returned gradients for three Pure ASGD stepsize rules:
\emph{Delay-independent} uses $\gamma_0$ for every update,
\emph{Delay-adaptive} adjusts the stepsize according to each gradient's delay, and
\emph{Delay-dependent constant} uses the maximum delay $\tau_{\max}$ to reduce $\gamma_0$ uniformly for all updates.
In Figure~\ref{fig:numerical-experiments}(\subref{fig:exp-mlp-rules}), \emph{Delay-independent} and \emph{Delay-adaptive} yield similar losses at a given $N$, while loss falls much more slowly with \emph{Delay-dependent constant}.

\paragraph{Time Efficiency.}
To examine the effect of the stepsize allocation in~\eqref{eq:positive-mixture-weights}, we compare training loss over time $T$ under different stepsize rules for Pure ASGD with 2 fast and 62 slow workers.
The two schemes with delay-independent constant stepsizes are \emph{Shared}, which uses the same stepsize for all workers, and \emph{Worker-specific}, which assigns worker $i$ a stepsize proportional to its weight $\alpha_i$.
The comparison also includes \emph{Delay-adaptive} and two time-optimal methods, Ringmaster ASGD~\citep{maranjyan_RingmasterASGDFirst_2025} and Rennala SGD~\citep{tyurin_OptimalTimeComplexities_2023}.
We tune the stepsize separately for each scheme (see Appendix~\ref{app:mnist-mlp} for details).
As shown in Figure~\ref{fig:numerical-experiments}(\subref{fig:exp-mlp-wc}), \emph{Worker-specific} achieves a lower training loss than \emph{Shared}.
Although it uses every returned gradient, its loss curve closely tracks that of Ringmaster ASGD, which discards gradients according to their delays.

\section{Conclusion}
In this paper, we show that Pure ASGD with a delay-independent constant stepsize matches the best-known oracle complexity without requiring bounded delays or gradients. Moreover, worker-specific constant stepsizes enable Pure ASGD to achieve optimal time complexity under fixed computation times. An interesting direction is to extend this result to time-varying worker speeds.

% \section*{Acknowledgements}

% \textbf{Do not} include acknowledgements in the initial version of the paper

% If a paper is accepted, the final camera-ready version can (and usually should)
% include acknowledgements.  Such acknowledgements should be placed at the end of
% the section, in an unnumbered section that does not count towards the paper
% page limit. Typically, this will include thanks to reviewers who gave useful
% comments, to colleagues who contributed to the ideas, and to funding agencies
% and corporate sponsors that provided financial support.

\section*{Impact Statement}

This paper presents work whose goal is to advance the field of Machine
Learning. There are many potential societal consequences of our work, none
which we feel must be specifically highlighted here.


\bibliography{constant-stepsize-convergence}
\bibliographystyle{icml2026}

%%%%%%%%%%%%%%%%%%%%%%%%%%%%%%%%%%%%%%%%%%%%%%%%%%%%%%%%%%%%%%%%%%%%%%%%%%%%%%%
%%%%%%%%%%%%%%%%%%%%%%%%%%%%%%%%%%%%%%%%%%%%%%%%%%%%%%%%%%%%%%%%%%%%%%%%%%%%%%%
% APPENDIX
%%%%%%%%%%%%%%%%%%%%%%%%%%%%%%%%%%%%%%%%%%%%%%%%%%%%%%%%%%%%%%%%%%%%%%%%%%%%%%%
%%%%%%%%%%%%%%%%%%%%%%%%%%%%%%%%%%%%%%%%%%%%%%%%%%%%%%%%%%%%%%%%%%%%%%%%%%%%%%%
\newpage
\appendix
\onecolumn
\section{Additional Related Work}
\label{app:related-background}

\paragraph{Fixed Delays and Stochastic Noise.}
In smooth convex optimization, the effect of fixed delays becomes asymptotically negligible relative to stochastic noise~\citep{agarwal_DistributedDelayedStochastic_2011}.
For convex quadratics, \citet{arjevani_TightConvergenceAnalysis_2020} establish tight finite-time bounds in which fixed delays affect the deterministic term while leaving the leading stochastic term unchanged.
We study smooth non-convex objectives with delays that may vary across updates and be arbitrarily large.

\paragraph{Delay Adaptation and Compensation.}
Delay-adaptive stepsizes and delay-robust updates have been studied in convex and strongly convex optimization~\citep{sra_AdaDelayDelayAdaptive_2016,aviv_AsynchronousDistributedLearning_2021,feyzmahdavian_AsynchronousIterationsOptimization_2023}.
\citet{wu_DelayadaptiveStepsizesAsynchronous_2022} give a framework for delay-adaptive asynchronous iterations that covers proximal incremental gradient and block-coordinate descent methods.
Delay compensation methods correct stale gradients before applying them~\citep{zhang_StochasticAsynchronousGradient_2022}.
For example, \citet{zheng_AsynchronousStochasticGradient_2017} use a first-order Taylor expansion with an efficient Hessian approximation to estimate the gradient at the current iterate.

\paragraph{Virtual Iterates.}
Virtual iterates help quantify the discrepancy between asynchronous and serial updates~\citep{mania_PerturbedIterateAnalysis_2017,leblond_ImprovedAsynchronousParallel_2018,stich_ErrorfeedbackFrameworkSGD_2020}.
Several ASGD analyses update a virtual iterate as if each gradient were available when its computation was assigned.
The gap between the virtual and actual iterates then depends only on pending computations~\citep{koloskova_SharperConvergenceGuarantees_2022,mishchenko_AsynchronousSGDBeats_2022,leconte_QueuingDynamicsAsynchronous_2024}.
\citet{islamov_AsGradSharpUnified_2024} use periodic restarts of virtual iterates to study how gradient arrival order and computation assignment order affect convergence.

A direct bound on delayed-gradient errors can count the variance of the same noise term up to $W-1$ times, once for each other pending computation.
In Section~\ref{sec:variance-control}, we construct a separate auxiliary sequence for each computation $j$, starting at its read iterate $x_{r_j}$.
The correction in~\eqref{eq:auxiliary-sequence} cancels the current noise term in each increment of this sequence.
Combining the contraction of the correction with the path inequality in Lemma~\ref{lem:path} yields an extra factor of $\gamma L$ in the variance bound per computation.
Under our stepsize bound, this gain offsets the factor $W-1$ from repeated counting.

\paragraph{Asynchronous Optimization in Other Settings.}
Classical work on asynchronous optimization also covers decentralized and shared-memory systems~\citep{tsitsiklis_DistributedAsynchronousDeterministic_1986,bertsekas_ParallelDistributedComputation_1997}.
For convex consensus problems, \citet{wu_AsynchronousDistributedOptimization_2026} show that with delay-independent stepsizes, asynchronous Prox-DGD and DGD-ATC can converge to the fixed-point sets of their synchronous counterparts.
In shared-memory systems, lock-free methods such as Hogwild!~\citep{recht_HogwildLockfreeApproach_2011} allow concurrent coordinate updates and potentially inconsistent reads.
In our parameter-server model, each worker evaluates its gradient at a single complete iterate, which may be stale when the gradient arrives.

\section{Experimental Details}
\label{app:numerical-details}

\paragraph{Simulation Protocol.}
We use an event-driven simulator to model asynchronous gradient computations.
Communication and parameter updates take no simulated time.

The simulator maintains a global priority queue ordered by completion time, with ties broken in increasing order of worker index.
At each event, it removes the entry with the earliest completion time and advances the simulation clock to that time.
In simulations of Algorithm~\ref{alg:variants-of-standard-asgd}, a busy worker queues new tasks and processes them in assignment order.
Each worker evaluates its gradient at the iterate $x_r$ specified when the computation was assigned.
If the gradient arrives when the current iterate is $x_k$, its delay is $\tau=k-r$.

In Pure ASGD, each returning worker immediately starts a new computation at the updated iterate.
Consequently, the sequence of returning workers $\{i_k\}$ uniquely determines the delay sequence $\{\tau_k\}$.
In comparisons that vary only the stepsize rule, all methods share the same computation schedule and thus the same delay sequence within each trial.
They also share the same initial point and sequence of mini-batches or noise samples.

\subsection{Experiments with Exact Gradients}
\label{app:exact-gradients}

\paragraph{Comparison of Error Bounds.}
Figure~\ref{fig:det-error-bounds} compares the error bounds for Pure ASGD with exact gradients on the objective in~\eqref{eq:test-objective}, whose exact smoothness constant is $L=6$.
Each run uses $W=8$ workers, $N=35{,}000$ updates, and the stepsize $\gamma=\gamma_{\max}$ from Theorem~\ref{thm:deterministic-convergence}.
The initial point is given by $(x_0)_r=2+\frac{1}{2}\sin r$.
Under the \emph{Slow}~$\times M$ setting defined in Section~\ref{sec:path-inequality}, we vary $M$ over $\{1,10,100,1000\}$.
For each run, the accumulated error and descent terms are given by
\[
  E_N:=\frac{\gamma}{2}\sum_{k=0}^{N-1}\|e_k\|^2,
  \qquad
  D_N:=\frac{\gamma}{2}\sum_{k=0}^{N-1}
  \bigl(\|\nabla F(x_k)\|^2+(1-\gamma L)\|\nabla F(x_{k-\tau_k})\|^2\bigr).
\]

The path bound $B_{\mathrm{path}}$ is given by the right-hand side of~\eqref{eq:accumulated-error-bound} with $c$ as in Appendix~\ref{pf:deterministic-convergence}.

\citet[Appendix~A.3.1, proof of Lemma~14]{koloskova_SharperConvergenceGuarantees_2022} use the Cauchy--Schwarz inequality and a counting argument to bound the accumulated squared distances between current and stale iterates.
For exact gradients, combining their argument with $L$-smoothness yields
\[
  E_N \le \frac{\gamma L^2}{2}\sum_{k=0}^{N-1}\tau_k
    \sum_{i=k-\tau_k}^{k-1}\|x_{i+1}-x_i\|^2
  \le \frac{\gamma L^2\tau_{\max}(W-1)}{2}
    \sum_{i=0}^{N-2}\|x_{i+1}-x_i\|^2
  =: B_{\mathrm{CS}}.
\]
The last inequality follows from~\eqref{eq:counting-property} and $\tau_k\le\tau_{\max}:=\max_{0\le k<N}\tau_k$.

\subsection{Experiments on MNIST with a Two-Layer MLP}
\label{app:mnist-mlp}

\begin{figure}[!htbp]
  \centering
  \begin{subfigure}{0.32\linewidth}
    \centering
    \includegraphics[width=\linewidth]{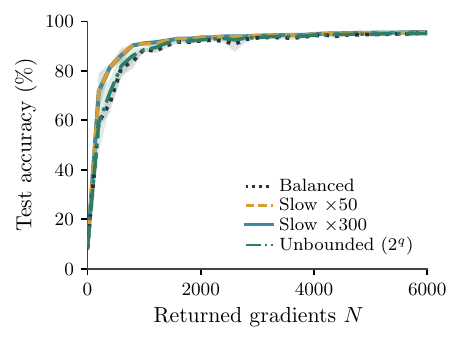}
    \subcaption{Delay independence}
    \label{fig:appendix-mlp-acc-a}
  \end{subfigure}\hfill
  \begin{subfigure}{0.32\linewidth}
    \centering
    \includegraphics[width=\linewidth]{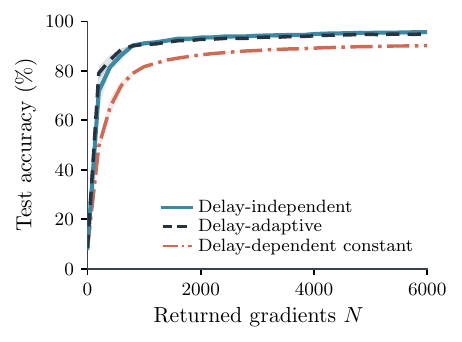}
    \subcaption{Oracle efficiency}
    \label{fig:appendix-mlp-acc-b}
  \end{subfigure}\hfill
  \begin{subfigure}{0.32\linewidth}
    \centering
    \includegraphics[width=\linewidth]{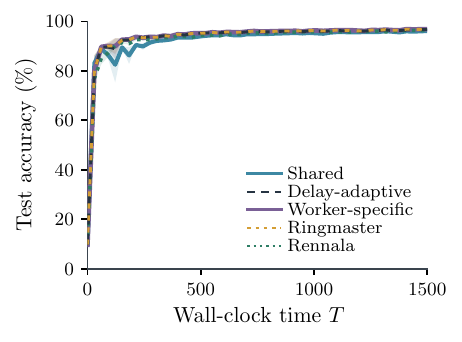}
    \subcaption{Time efficiency}
    \label{fig:appendix-mlp-acc-c}
  \end{subfigure}
  \caption{Test accuracy on MNIST for the same runs as in Figure~\ref{fig:numerical-experiments} (mean~$\pm$~std over three independent trials).}
  \label{fig:appendix-mlp-acc}
\end{figure}

\paragraph{Experimental Setup.}
The MLP has two fully connected layers with output dimensions of $64$ and $10$, respectively.
A ReLU activation follows the first layer, and the network is trained using cross-entropy loss.
For each layer with input dimension $d_{\mathrm{in}}$, the biases are initialized to zero and the weights are drawn independently from $\mathcal N(0,\frac{2}{d_{\mathrm{in}}})$.
Each stochastic gradient uses a mini-batch of $64$ training examples sampled uniformly with replacement.
For each setting, training loss (Figure~\ref{fig:numerical-experiments}) and test accuracy (Figure~\ref{fig:appendix-mlp-acc}) are averaged over the same three independent trials.

Each trial in Figures~\ref{fig:numerical-experiments}(\subref{fig:exp-mlp-regimes}) and~\ref{fig:numerical-experiments}(\subref{fig:exp-mlp-rules}) uses $W=16$ workers and $6000$ server updates.
For Figure~\ref{fig:numerical-experiments}(\subref{fig:exp-mlp-wc}), the simulation runs until $T=1500$ with $W=64$ workers and fixed computation times $h_1=h_2=1$ and $h_3,\ldots,h_{64}$ evenly spaced in $[80,120]$.
The allocation in~\eqref{eq:positive-mixture-weights} uses $m_*=2$.
Ringmaster ASGD~\citep[Algorithm~4]{maranjyan_RingmasterASGDFirst_2025} uses a delay threshold of $R=2$, and Rennala SGD~\citep[Method~4]{tyurin_OptimalTimeComplexities_2023} averages $S=2$ fresh gradients per update.
Within each trial, the initial point, mini-batch sequence, and worker return order are identical across all five schemes.
The three Pure ASGD schemes use all $3911$ gradients returned by $T=1500$, while Ringmaster ASGD and Rennala SGD discard $911$ and $1911$, respectively.

\paragraph{Stepsize Selection.}
Since $L$ and $\sigma^2$ are unknown for the MLP, the stepsizes are chosen empirically.
For Figures~\ref{fig:numerical-experiments}(\subref{fig:exp-mlp-regimes}) and~\ref{fig:numerical-experiments}(\subref{fig:exp-mlp-rules}), we replace each prefactor of the form $\frac{c}{LW}$ in the theoretical stepsize bounds with $\gamma_0=0.05$, preserving each rule's dependence on delay~\citep{mishchenko_AsynchronousSGDBeats_2022,koloskova_SharperConvergenceGuarantees_2022}.

For Figure~\ref{fig:numerical-experiments}(\subref{fig:exp-mlp-wc}), the stepsize for each of the five schemes is tuned independently over the search grid $\{0.02\cdot 2^j\mid j=-6,\ldots,6\}$.
\emph{Shared} and Ringmaster ASGD use the candidate stepsize directly, while Rennala SGD applies it to the averaged gradient.
\emph{Delay-adaptive} uses it as the stepsize upper bound.
For \emph{Worker-specific}, the candidate specifies the stepsize for the fast workers, and the slow workers' stepsize follows from the relative weights in~\eqref{eq:positive-mixture-weights}.

For each scheme, we select the candidate stepsize with the lowest time-averaged training loss across three tuning trials.
Tuning and evaluation use independent trials.
Table~\ref{tab:stepsize-rules} summarizes the stepsizes for all three experiments.

\begin{table}[H]
  \centering
  \caption{MLP stepsizes for Figures~\ref{fig:numerical-experiments} and~\ref{fig:appendix-mlp-acc}. $\rho_k=\min\{1,\frac{W}{2(\tau_k+1)}\}$, $\tau_{\max}$ is the largest delay across the three precomputed \emph{Slow}~$\times 300$ schedules, and $\alpha_i$ is the weight in~\eqref{eq:positive-mixture-weights}.}
  \label{tab:stepsize-rules}
  \small
  \begin{tabular*}{0.92\linewidth}{@{\extracolsep{\fill}}lccc@{}}
    \toprule
    Stepsize rule or method & Fig.~\ref{fig:numerical-experiments}(\subref{fig:exp-mlp-regimes})
                            & Fig.~\ref{fig:numerical-experiments}(\subref{fig:exp-mlp-rules})
                            & Fig.~\ref{fig:numerical-experiments}(\subref{fig:exp-mlp-wc}) \\
    \midrule
    Delay-independent (Shared) & $\gamma_0$ & $\gamma_0$ & $0.16$ \\
    \addlinespace[2pt]
    Delay-adaptive             & --- & $\gamma_0\rho_k$ & $0.32\,\rho_k$ \\
    \addlinespace[2pt]
    Delay-dependent constant   & --- & $\gamma_0\sqrt{\frac{W}{\tau_{\max}}}$ & --- \\
    \addlinespace[2pt]
    Worker-specific            & --- & --- & $0.32\,\frac{\alpha_i}{\alpha_1}$ \\
    \addlinespace[2pt]
    Ringmaster ASGD            & --- & --- & $0.32$ \\
    \addlinespace[2pt]
    Rennala SGD                & --- & --- & $0.64$ \\
    \bottomrule
  \end{tabular*}
\end{table}

\paragraph{Effect of Stepsize Allocation.}
To isolate the effect of assigning larger stepsizes to faster workers, we compare \emph{Shared} and \emph{Worker-specific} on the same evaluation trials with $\sum_{i=1}^W \gamma_i=0.02$ fixed.
At $T=1500$, the mean training losses are $1.467$ and $0.399$, respectively.
This result suggests that assigning larger stepsizes to faster workers can improve the time efficiency of Pure ASGD even when the sum of the stepsizes is held fixed.

\subsection{Additional Experiments}
\label{app:additional-convergence}
We also conduct experiments on two non-convex problems with known smoothness constants $L$: the synthetic objective~\eqref{eq:test-objective} and regularized logistic regression on MNIST.
For both problems, the evaluation metric is the average squared gradient norm $\frac{1}{N}\sum_{k=0}^{N-1}\|\nabla F(x_k)\|^2$ over the first $N$ updates.

\paragraph{Experimental Setup.}
For the synthetic objective~\eqref{eq:test-objective}, the initial point is the same as in Appendix~\ref{app:exact-gradients}.
Each stochastic gradient $\nabla f(x;\xi)=\nabla F(x)+\zeta$ uses independent noise $\zeta\sim\mathcal N(0,\frac{\sigma^2}{d}I_d)$ with $\sigma=6$.

The MNIST task is to classify digits as even or odd.
The objective combines logistic loss with a non-convex regularizer~\citep{antoniadis_PenalizedLikelihoodRegression_2011,islamov_AsGradSharpUnified_2024}
\[
  F(x) = \frac{1}{n}\sum_{m=1}^{n}\log\bigl(1 + e^{-y_m a_m^\top x}\bigr)
         + \lambda\sum_{r=1}^{d}\frac{x_r^2}{1 + x_r^2},
  \qquad \lambda = 0.05,
\]
where $n$ is the number of training samples, $y_m\in\{-1,1\}$ is the label of sample $m$, and $x_r$ is the $r$-th coordinate of $x$.
We scale pixel values to $[0,1]$, append a constant feature of value $1$, and normalize each resulting feature vector $a_m$ to unit norm.
With $A=[a_1,\ldots,a_n]^\top$, the exact smoothness constant is $L=\frac{1}{4n}\|A\|_2^2+2\lambda\approx 0.2036$.
The initial point is $x_0=0$, and the mini-batch size is $64$.

All experiments in this subsection use $W=16$ workers.
Results are averaged over five independent trials on the synthetic objective and three on MNIST.

\begin{figure}[!htbp]
  \centering
  \begin{subfigure}{0.32\linewidth}
    \centering
    \includegraphics[width=\linewidth]{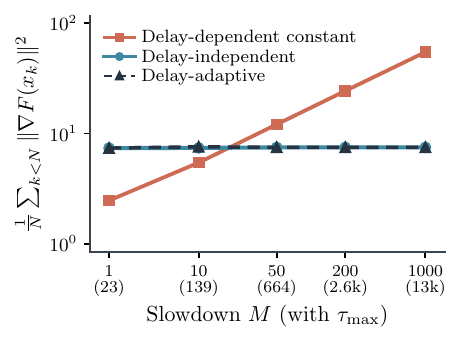}
    \subcaption{Synthetic, $\gamma=\frac{1}{8LW}$}
    \label{fig:exp-synth-delay}
  \end{subfigure}\hfill
  \begin{subfigure}{0.32\linewidth}
    \centering
    \includegraphics[width=\linewidth]{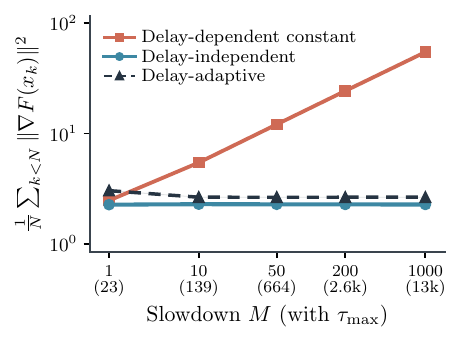}
    \subcaption{Synthetic, $\gamma=\frac{1}{2LW}$}
    \label{fig:appendix-synth-2lw}
  \end{subfigure}\hfill
  \begin{subfigure}{0.32\linewidth}
    \centering
    \includegraphics[width=\linewidth]{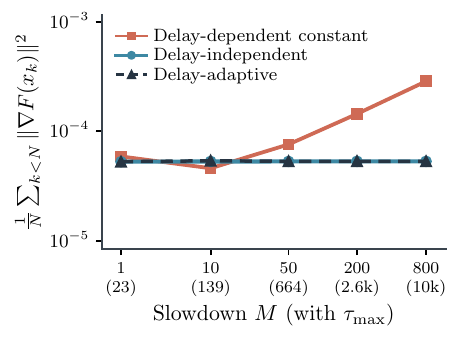}
    \subcaption{MNIST logistic regression, $\gamma=\frac{1}{8LW}$}
    \label{fig:appendix-mnist-logreg-a}
  \end{subfigure}
  \caption{Sensitivity of Pure ASGD to worker slowdowns under three stepsize rules at fixed gradient budgets. For each objective and $M$, the value in parentheses is the maximum delay $\tau_{\max}$ across all precomputed schedules.}
  \label{fig:appendix-delay}
\end{figure}

\paragraph{Delay Independence and Oracle Efficiency.}
Figure~\ref{fig:appendix-delay} compares the three Pure ASGD stepsize rules in Table~\ref{tab:delay-stepsizes} across \emph{Slow}~$\times M$ settings.
The delay-adaptive and delay-dependent constant stepsizes are based on \citet[Theorem~3, part~3]{mishchenko_AsynchronousSGDBeats_2022} and \citet[Lemma~14]{koloskova_SharperConvergenceGuarantees_2022}, respectively.
The number of updates is fixed at $N=20{,}000$ on the synthetic objective and $N=12{,}000$ on MNIST.
\begin{table}[H]
  \centering
  \caption{Stepsize rules for Pure ASGD in Figure~\ref{fig:appendix-delay}.}
  \label{tab:delay-stepsizes}
  \small
  \begin{tabular}{@{}l@{\hspace{3em}}c@{}}
    \toprule
    Stepsize rule & Stepsize $\gamma_k$ \\
    \midrule
    Delay-independent        & $\gamma$ \\
    \addlinespace[2pt]
    Delay-adaptive           & $\displaystyle\min\left\{\gamma,\frac{1}{4L(\tau_k+1)}\right\}$ \\
    \addlinespace[4pt]
    Delay-dependent constant & $\displaystyle\frac{1}{2L\sqrt{W\tau_{\max}}}$ \\
    \bottomrule
  \end{tabular}
\end{table}

Figures~\ref{fig:appendix-delay}(\subref{fig:exp-synth-delay}) and~\ref{fig:appendix-delay}(\subref{fig:appendix-mnist-logreg-a}) use $\gamma=\frac{1}{8LW}$, the largest stepsize allowed by Theorem~\ref{thm:stochastic-convergence}.
Although $\tau_{\max}$ grows substantially with $M$, the average squared gradient norm under the delay-independent rule remains nearly constant on both objectives.
With the delay-dependent constant stepsize, this average rises sharply at large $M$.

In both subfigures, the curves for the delay-adaptive and delay-independent rules nearly coincide.
This may be because, with $\gamma=\frac{1}{8LW}$, the two rules use different stepsizes in at most $3.22\%$ of updates for each tested value of $M$.

To examine how a constant stepsize performs when the adaptive rule frequently selects a smaller one, we adopt the larger stepsize cap $\gamma=\frac{1}{2LW}$ from the delay-adaptive rule of \citet[Theorem~3, part~3]{mishchenko_AsynchronousSGDBeats_2022}.
Figure~\ref{fig:appendix-delay}(\subref{fig:appendix-synth-2lw}) uses the same schedules and noise samples as Figure~\ref{fig:appendix-delay}(\subref{fig:exp-synth-delay}).
For each $M$, the adaptive rule now uses a stepsize below $\gamma$ in more than $99.7\%$ of updates.
Interestingly, the constant stepsize $\gamma$ yields a lower average squared gradient norm than the delay-adaptive rule at every tested value of $M$.

\begin{figure}[H]
  \centering
  \begin{subfigure}{0.32\linewidth}
    \centering
    \includegraphics[width=\linewidth]{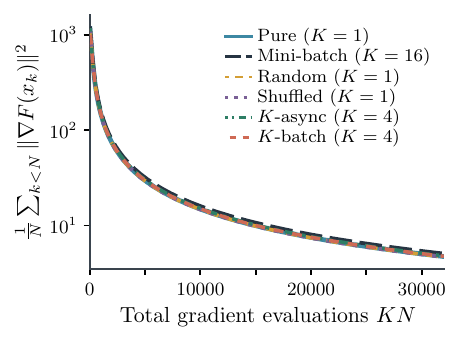}
    \subcaption{Synthetic objective}
  \end{subfigure}\hspace{0.04\linewidth}%
  \begin{subfigure}{0.32\linewidth}
    \centering
    \includegraphics[width=\linewidth]{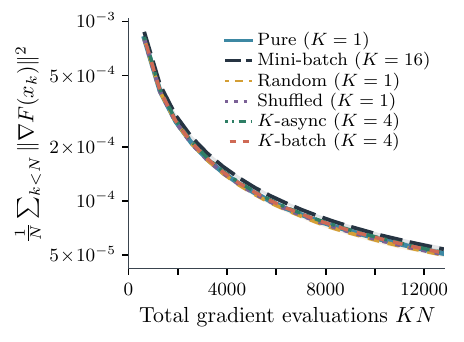}
    \subcaption{MNIST logistic regression}
  \end{subfigure}
  \caption{Convergence of six ASGD variants at equal gradient budgets under \emph{Slow}~$\times 1000$, with $\gamma=\frac{K}{8LW}$.}
  \label{fig:appendix-variants}
\end{figure}

\paragraph{ASGD Variants at Equal Gradient Budgets.}
With $\gamma=\frac{K}{8LW}$, the bound in Theorem~\ref{thm:aggregation-stochastic-convergence} depends on $K$ and $N$ only through their product $KN$.
Figure~\ref{fig:appendix-variants} compares six ASGD variants under \emph{Slow}~$\times 1000$, with up to $32{,}000$ stochastic gradient evaluations on the synthetic objective and $12{,}800$ on MNIST.
The six convergence curves nearly coincide on both problems.

\section{Appendix for Section~\ref{sec:deterministic}}
\subsection{Proof of Lemma~\ref{lem:path}}
\label{pf:path-inequality}

Notice that the triangle inequality gives
\[
  \|v_m-v_0\|\le \sum_{i=0}^{m-1}\|v_{i+1}-v_i\|.
\]
Each term on the right depends only on two consecutive vectors, and the bound contains no extra factor of $m$.
We seek a similar bound for $\|v_m-v_0\|^2$.
A way to obtain terms of degree 2 while preserving this local structure is to multiply each increment norm $\|v_{i+1}-v_i\|$ by its upper bound $\|v_i\|+\|v_{i+1}\|$.
This gives the candidate sum
\[
  \sum_{i=0}^{m-1}
  (\|v_i\|+\|v_{i+1}\|)\|v_{i+1}-v_i\|.
\]
For Lemma~\ref{lem:path}, it is enough to show that this sum is at least $\frac{1}{2}\|v_m-v_0\|^2$.

\begin{proof}
If $v_m=v_0$, the inequality holds trivially. If $v_m\neq v_0$, let
\[
  u=\frac{v_m-v_0}{\|v_m-v_0\|},
  \qquad
  a_i=\langle v_i,u\rangle,\quad i=0,\ldots,m.
\]
Thus $a_i$ is the coordinate of $v_i$ in the direction of $u$, and $a_m-a_0=\langle v_m-v_0,u\rangle=\|v_m-v_0\|$. Since $\|u\|=1$, Cauchy--Schwarz gives
\[
  |a_i|=|\langle v_i,u\rangle|\le\|v_i\|,
  \qquad
  |a_{i+1}-a_i|=|\langle v_{i+1}-v_i,u\rangle|
    \le\|v_{i+1}-v_i\|.
\]
Then we have
\[
\begin{aligned}
  (\|v_i\|+\|v_{i+1}\|)\|v_{i+1}-v_i\|
  &\ge(|a_i|+|a_{i+1}|)|a_{i+1}-a_i|\\
  &\ge |a_{i+1}||a_{i+1}-a_i|
    +|a_i|\bigl||a_{i+1}|-|a_i|\bigr|\\
  &\ge |a_{i+1}|(a_{i+1}-a_i)+a_i(|a_{i+1}|-|a_i|)\\
  &= a_{i+1}|a_{i+1}|-a_i|a_i|.
\end{aligned}
\]
Summing over the segments yields
\[
  a_m|a_m|-a_0|a_0|
  \le \sum_{i=0}^{m-1}(\|v_i\|+\|v_{i+1}\|)\|v_{i+1}-v_i\|.
\]

If $a_0a_m\ge 0$, then
\[
  a_m|a_m|-a_0|a_0|
  = (|a_m|+|a_0|)(a_m-a_0)
  \ge (a_m-a_0)^2.
\]
If $a_0<0<a_m$, then
\[
  a_m|a_m|-a_0|a_0|
  = a_m^2+a_0^2
  \ge \frac{(a_m-a_0)^2}{2}.
\]
In either case, the sum is at least $\frac{1}{2}\|v_m-v_0\|^2$.
\end{proof}

\subsection{Proof of Theorem~\ref{thm:deterministic-convergence}}
\label{pf:deterministic-convergence}

\begin{proof}
Applying Lemma~\ref{lem:path} to bound each $\|e_k\|^2$ and using the counting property~\eqref{eq:counting-property} with $\tau_C=W$, we obtain
\[
  \frac{\gamma}{2}\sum_{k=0}^{N-1}\|e_k\|^2
  \le \frac{\gamma(W-1)}{2}\sum_{i=0}^{N-2}a_i,
\]
where
\[
  a_i:=2\|d_i\|\bigl(\|\nabla F(x_i)\|+\|\nabla F(x_{i+1})\|\bigr).
\]
By $L$-smoothness and~\eqref{eq:det-update},
\[
\begin{aligned}
  a_i &\le 2L\|x_{i+1}-x_i\|\bigl(\|\nabla F(x_i)\|+\|\nabla F(x_{i+1})\|\bigr)\\
      &= 2\gamma L\|\nabla F(x_{i-\tau_i})\|\bigl(\|\nabla F(x_i)\|+\|\nabla F(x_{i+1})\|\bigr).
\end{aligned}
\]
Applying Young's inequality separately to the two products with the same $c>0$ yields
\begin{equation}
  \label{eq:accumulated-bound}
  \frac{\gamma(W-1)}{2}\sum_{i=0}^{N-2}a_i
  \le (W-1)\gamma^2 L\sum_{i=0}^{N-2}\left[
    c\|\nabla F(x_{i-\tau_i})\|^2
    +\frac{1}{2c}\bigl(\|\nabla F(x_i)\|^2+\|\nabla F(x_{i+1})\|^2\bigr)\right].
\end{equation}
Notice that
\[
  \sum_{i=0}^{N-2}\bigl(\|\nabla F(x_i)\|^2+\|\nabla F(x_{i+1})\|^2\bigr)
  \le 2\sum_{k=0}^{N-1}\|\nabla F(x_k)\|^2.
\]
Applying this inequality to~\eqref{eq:accumulated-bound} yields
\[
  E_N \le \gamma^2 L(W-1)\left(
    \frac{1}{c}\sum_{k=0}^{N-1}\|\nabla F(x_k)\|^2
    +c\sum_{i=0}^{N-2}\|\nabla F(x_{i-\tau_i})\|^2
  \right).
\]
Extending the second sum to $i=N-1$ gives~\eqref{eq:accumulated-error-bound}.
Substituting~\eqref{eq:accumulated-error-bound} into~\eqref{eq:sum-descent} yields
\begin{equation}
  \label{eq:det-descent-coefficients}
  \begin{aligned}
    F(x_N)-F(x_0)
    &\le -\frac{\gamma}{2}\biggl(1-\frac{2(W-1)\gamma L}{c}\biggr)
      \sum_{k=0}^{N-1}\|\nabla F(x_k)\|^2\\
    &\quad -\frac{\gamma}{2}\bigl(1-\gamma L(1+2c(W-1))\bigr)
      \sum_{k=0}^{N-1}\|\nabla F(x_{k-\tau_k})\|^2.
  \end{aligned}
\end{equation}
For $W=1$, all delays vanish, and the same bound follows directly from~\eqref{eq:sum-descent}.
For $W>1$, equating the two factors in parentheses in~\eqref{eq:det-descent-coefficients} gives
\[
  c=\frac{-1+\sqrt{1+16(W-1)^2}}{4(W-1)}.
\]
Substituting the above choice of $c$ and dropping the nonpositive delayed-gradient term yields
\[
  \sum_{k=0}^{N-1}\left\|\nabla F(x_k)\right\|^2
  \le \frac{1}{s(\gamma)}(F(x_0)-F(x_N))\le \frac{\Delta_0}{s(\gamma)},
\]
where $$s(\gamma):=\frac{\gamma}{2}\left(1-\frac{1+\sqrt{1+16(W-1)^2}}{2}\gamma L\right).$$
The maximum of $s(\gamma)$ is attained at
\[
  \gamma_{\max}=\frac{1}{L\bigl(1+\sqrt{1+16(W-1)^2}\bigr)}.
\]
Hence, when $\gamma \in (0, \gamma_{\max}]$, we have $s(\gamma)\ge\frac{\gamma}{4}$, and
\[
  \sum_{k=0}^{N-1}\|\nabla F(x_k)\|^2
  \le \frac{4\Delta_0}{\gamma}.
\]
Dividing by $N$ gives the result.
Since the partial sums are uniformly bounded, $\sum_{k=0}^{\infty}\|\nabla F(x_k)\|^2$ converges, so $\lim_{k\to\infty}\|\nabla F(x_k)\|=0$.
\end{proof}

\subsection{Tightness of the Stepsize Bound}
\label{pf:stepsize-sharpness}
\begin{proof}[Proof of Remark~\ref{rmk:stepsize-sharpness}]
In each round, all $W$ workers return their gradients simultaneously, and the server processes them in the order $1,\ldots,W$.
The first $W$ updates use gradients computed at $x_0$.
For $k\ge W$, the worker whose gradient is used at update $k$ began computing it at $x_{k-W+1}$ immediately after update $k-W$.
Thus, for $F(x)=\frac{L}{2}x^2$, letting $\eta:=\gamma L>0$ and setting $x_j:=x_0$ for $1-W\le j<0$, we obtain
\begin{equation}
  \label{eq:cyclic-recurrence}
  x_{k+1} = x_k - \eta x_{k+1-W}, \qquad \forall k\ge 0.
\end{equation}
For $W=1$, \eqref{eq:cyclic-recurrence} reduces to $x_{k+1}=(1-\eta)x_k$, which converges to $0$ if and only if $0<\eta<2$ and diverges exponentially for $\eta>2$.

For $W\ge 2$, define $s_k:=(x_k,x_{k-1},\ldots,x_{k-W+1})^\top$.
Then~\eqref{eq:cyclic-recurrence} can be written as the linear iteration
\[
  s_{k+1}=As_k,\qquad s_0=x_0\mathbf{1},\qquad
  A:=
  \begin{pmatrix}
    1 & 0 & \cdots & 0 & -\eta \\
    1 & 0 & \cdots & 0 & 0 \\
    0 & 1 & \ddots & \vdots & \vdots \\
    \vdots & \ddots & \ddots & 0 & 0 \\
    0 & \cdots & 0 & 1 & 0
  \end{pmatrix}.
\]
Expanding $\det(zI-A)$ along the first row gives the characteristic polynomial
\[
  p(z):=\det(zI-A)=(z-1)z^{W-1}+\eta=z^W-z^{W-1}+\eta.
\]

We first show that $x_k\to 0$ from this initial state requires every eigenvalue of $A$ to lie strictly inside the unit disk.
For any eigenvalue $\lambda$, the identity $\lambda^{W-1}(\lambda-1)=-\eta$ implies that
\[
  q_\lambda^\top:=\bigl(1,\lambda-1,\lambda(\lambda-1),\ldots,\lambda^{W-2}(\lambda-1)\bigr)
\]
is a left eigenvector of $A$ with $q_\lambda^\top A=\lambda q_\lambda^\top$.
Thus,
\[
  q_\lambda^\top s_k
  =\lambda^k q_\lambda^\top s_0
  =\lambda^k x_0\biggl(1+(\lambda-1)\sum_{j=0}^{W-2}\lambda^j\biggr)
  =\lambda^{k+W-1}x_0.
\]
Since $p(0)=\eta>0$ and $x_0\neq 0$, we have $q_\lambda^\top s_0=\lambda^{W-1}x_0\neq 0$.
Hence $x_k\to 0$ implies $s_k\to 0$ and therefore $|\lambda|<1$.
If $|\lambda|>1$, then $\|s_k\|_\infty\ge\frac{|q_\lambda^\top s_k|}{\|q_\lambda\|_1}=\Omega(|\lambda|^k)$.

Factor $p(z)=\prod_{m=1}^{W}(z-\lambda_m)$ over $\mathbb C$ with roots counted by multiplicity.
Taking the logarithmic derivative at $z=1$, where $p(1)=\eta$ and $p'(1)=1$, and taking real parts yields
\[
  \frac{1}{\eta}
  = \frac{p'(1)}{p(1)}
  = \sum_{m=1}^{W}\operatorname{Re}\!\left(\frac{1}{1-\lambda_m}\right)
  = \sum_{m=1}^{W}\left(\frac{1}{2}+\frac{1-|\lambda_m|^2}{2|1-\lambda_m|^2}\right),
\]
using $\operatorname{Re}\bigl(\frac{1}{1-\lambda}\bigr)=\frac{1-\operatorname{Re}\lambda}{|1-\lambda|^2}=\frac{1}{2}+\frac{1-|\lambda|^2}{2|1-\lambda|^2}$.
If $x_k\to 0$, then $|\lambda_m|<1$ for all $m$, so every summand exceeds $\frac{1}{2}$ and hence $\frac{1}{\eta}>\frac{W}{2}$, i.e., $\gamma=\frac{\eta}{L}<\frac{2}{WL}$.
If $\gamma>\frac{2}{WL}$, then $\frac{1}{\eta}<\frac{W}{2}$, so at least one root satisfies $|\lambda_m|>1$ and $\|s_k\|_\infty$ grows at least exponentially.
\end{proof}

\begin{figure}[H]
  \centering
  \includegraphics[width=0.48\linewidth]{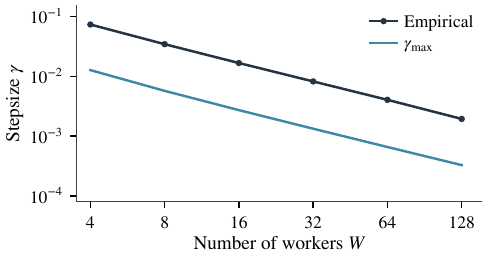}
  \caption{Scaling of the theoretical stepsize bound and empirical threshold with $W$ for Pure ASGD with exact gradients on~\eqref{eq:test-objective}.}
  \label{fig:det-stepsize-sharpness}
\end{figure}

\paragraph{Numerical illustration.}
We run Pure ASGD with exact gradients on the non-convex objective~\eqref{eq:test-objective}, using the same initial point as in Appendix~\ref{app:exact-gradients}.
As in Remark~\ref{rmk:stepsize-sharpness}, all workers have the same fixed computation time, and the server processes simultaneous gradient arrivals in increasing order of worker index.
For each $W\in\{4,8,16,32,64,128\}$, we estimate the stepsize threshold by bisection on $\bigl[\frac{1}{4WL},\frac{5}{2WL}\bigr]$, using $\|\nabla F(x_N)\|<10^{-2}$ after $N=6000$ updates as the convergence criterion.
Figure~\ref{fig:det-stepsize-sharpness} shows that the empirical stepsize threshold exhibits the predicted $\frac{1}{W}$ scaling.

\section{Appendix for Section~\ref{sec:stochastic}}
\subsection{Direct Stochastic Extension}
\label{app:direct-stochastic-complexity}
With $\zeta_j=\nabla f(x_{r_j};\xi_j)-\nabla F(x_{r_j})$ denoting the noise in gradient computation $j$, the descent lemma gives
\begin{align*}
F(x_{k+1}) - F(x_k)
&\le -\gamma \big\langle \nabla F(x_k), \nabla f(x_{k-\tau_k};\xi_{j_k}) \big\rangle + \frac{\gamma^2}{2}L \|\nabla f(x_{k-\tau_k};\xi_{j_k})\|^2\\
& = -\gamma \big\langle \nabla F(x_k), \nabla F(x_{k-\tau_k}) \big\rangle -\gamma\left\langle \nabla F(x_k), \zeta_{j_k} \right\rangle
\\
& \quad + \frac{\gamma^2}{2}L\left( \|\nabla F(x_{k-\tau_k})\|^2+ \|\zeta_{j_k}\|^2 + 2\langle \nabla F(x_{k-\tau_k}), \zeta_{j_k} \rangle \right).
\end{align*}
Under Assumption~\ref{ass:stochastic-assumption}, taking the conditional expectation given $\mathcal F_k$ yields
\begin{equation}
\label{eq:stochastic-descent}
\begin{aligned}
  \mathbb{E}[F(x_{k+1}) - F(x_k)\mid\mathcal F_k]
  &\le -\gamma \big\langle \nabla F(x_k), \nabla F(x_{k-\tau_k}) \big\rangle + \frac{\gamma^2L}{2}\left( \|\nabla F(x_{k-\tau_k})\|^2+ \sigma^2 \right)  \\
  & = -\frac{\gamma}{2}\left\|\nabla F(x_k)\right\|^2- \frac{\gamma}{2}(1-\gamma L)\left\|\nabla F(x_{k-\tau_k})\right\|^2\\
  &\quad  + \frac{\gamma}{2}\|\nabla F(x_k)-\nabla F(x_{k-\tau_k})\|^2 + \frac{\gamma^2L}{2}\sigma^2 .
  \end{aligned}
\end{equation}
Applying Lemma~\ref{lem:path} directly to bound the delayed-gradient error in~\eqref{eq:stochastic-descent} yields
\begin{equation}
\label{direct-bound}
\begin{aligned}
  \|\nabla F(x_k)-\nabla F(x_{k-\tau_k})\|^2
  & \le 2\sum_{i=k-\tau_k}^{k-1} \|\nabla F(x_{i+1})-\nabla F(x_i)\|
  \bigl(\|\nabla F(x_i)\|+\|\nabla F(x_{i+1})\|\bigr)\\
  &\le 2\sum_{i=k-\tau_k}^{k-1} L\|x_{i+1}-x_i\|
  \bigl(\|\nabla F(x_i)\|+\|\nabla F(x_{i+1})\|\bigr)\\
  &= 2\sum_{i=k-\tau_k}^{k-1} \gamma L\|\nabla F(x_{i-\tau_i})+\zeta_{j_i}\|
  \bigl(\|\nabla F(x_{i})\|+\|\nabla F(x_{i+1})\|\bigr).
  \end{aligned}
\end{equation}
Multiplying~\eqref{direct-bound} by $\frac{\gamma}{2}$ and summing over $k=0,\ldots,N-1$ bounds $E_N$.
By the counting property~\eqref{eq:counting-property} with $\tau_C=W$, each gradient increment $d_i$ appears at most $W-1$ times.
Applying Young's inequality to both products with the same $c>0$ yields the bound in~\eqref{eq:accumulated-bound}, with $\|\nabla F(x_{i-\tau_i})\|^2$ replaced by $\|\nabla F(x_{i-\tau_i})+\zeta_{j_i}\|^2$.
By Assumption~\ref{ass:stochastic-assumption},
\[
  \mathbb E\bigl[\|\nabla F(x_{i-\tau_i})+\zeta_{j_i}\|^2\mid\mathcal F_i\bigr]
  \le \|\nabla F(x_{i-\tau_i})\|^2+\sigma^2.
\]
Taking expectations and combining the sums as in Appendix~\ref{pf:deterministic-convergence} yields
\[
  \mathbb E[E_N]
  \le \gamma^2 L(W-1)\sum_{i=0}^{N-1}
  \left(\frac{1}{c}\mathbb E\|\nabla F(x_i)\|^2+c\mathbb E\|\nabla F(x_{i-\tau_i})\|^2\right)
  +cN\gamma^2 L(W-1)\sigma^2.
\]
If $W=1$, then $E_N=0$.
For $W>1$, absorbing both gradient sums into $\frac{1}{2}\mathbb E[D_N]$ term by term requires
\[
  \frac{\gamma L(W-1)}{c}\le\frac{1}{4},
  \qquad c\gamma L(W-1)\le\frac{1-\gamma L}{4}
  \qquad\Longleftrightarrow\qquad
  4\gamma L(W-1)\le c\le\frac{1-\gamma L}{4\gamma L(W-1)}.
\]
This interval is nonempty if and only if $16\gamma^2L^2(W-1)^2+\gamma L\le 1$.
Since the additional variance term is proportional to $c$, the left endpoint $c=4\gamma L(W-1)$ minimizes it over this interval. Thus,
\[
  \mathbb E[E_N]\le\frac{1}{2}\mathbb E[D_N]+4N\gamma^3L^2(W-1)^2\sigma^2.
\]
Substituting this bound into~\eqref{eq:stochastic-sum-descent} gives
\[
  \mathbb E[F(x_N)]-F(x_0)
  \le -\frac{1}{2}\mathbb E[D_N]+\frac{N\gamma^2L\sigma^2}{2}+4N\gamma^3L^2(W-1)^2\sigma^2.
\]

For $\gamma=\Theta(\frac{1}{WL})$, the additional variance term is of order $NW\gamma^2L\sigma^2$.
For stepsizes covered by~\eqref{eq:auxiliary-descent-bound}, the auxiliary sequence in Section~\ref{sec:variance-control} preserves the same descent term and reduces the additional variance term to $4N\gamma^3L^2(W-1)\sigma^2$, eliminating one factor of $W-1$.

\subsection{Proof of Theorem~\ref{thm:stochastic-convergence}}
\label{pf:stochastic-convergence}
\begin{proof}
\quad

\textbf{Part 1. Construction of the auxiliary sequence.}

As shown in \eqref{direct-bound}, the stochastic noise $\zeta_{j_i}$ in $\|x_{i+1}-x_i\|$ affects the analysis results.
Consider the following definition of the auxiliary sequence $\{y_{i,j}\}_{i\ge r_j}$:
\[
  y_{i,j}=x_{i} + \delta_{i,j}, \quad \delta_{r_j,j}=0,
\]
so that
\[
  y_{i+1,j}-y_{i,j} = (x_{i+1}-x_i) + (\delta_{i+1,j}-\delta_{i,j}) = -\gamma\nabla F(x_{i-\tau_i}) - \gamma\zeta_{j_i} + (\delta_{i+1,j}-\delta_{i,j}).
\]
In order to decouple the delayed-gradient error and the stochastic noise, $\delta_{i,j}$ can be defined recursively as follows:
\[
  \delta_{i+1,j} = \delta_{i,j} + \gamma\zeta_{j_i} + u_{i,j}, \quad i\ge r_j,
\]
where the second term $\gamma\zeta_{j_i}$ is used to cancel the stochastic noise in $x_{i+1}-x_i$.
For now, we leave $u_{i,j}$ unspecified but require it to be $\mathcal F_i$-measurable.
We seek a choice that controls the growth of $\delta_{i,j}$.
By Lemma~\ref{lem:path},
\begin{align*}
  \left\|\nabla F(y_{t,j})-\nabla F(y_{r_j,j})\right\|^2
  & = \left\|\sum_{i=r_j}^{t-1} \bigl(\nabla F(y_{i+1,j})-\nabla F(y_{i,j})\bigr)\right\|^2\\
  & \le 2\sum_{i=r_j}^{t-1} \|\nabla F(y_{i+1,j})-\nabla F(y_{i,j})\|
  \bigl(\|\nabla F(y_{i,j})\|+\|\nabla F(y_{i+1,j})\|\bigr)\\
  & \le 4\sum_{i=r_j}^{t-1} \|\nabla F(y_{i+1,j})-\nabla F(y_{i,j})\|\|\nabla F(y_{i,j})\|\\
  & \quad +2\sum_{i=r_j}^{t-1} \|\nabla F(y_{i+1,j})-\nabla F(y_{i,j})\|^2.
\end{align*}
By the smoothness of $F$ and $y_{i,j}=x_{i} + \delta_{i,j}$, we have
\begin{align*}
  \|\nabla F(y_{i+1,j})-\nabla F(y_{i,j})\|&\le L\|y_{i+1,j}-y_{i,j}\|,\\
  \|\nabla F(y_{i,j})\|&\le \|\nabla F(x_{i})\| + L\|\delta_{i,j}\|,\\
  \|\nabla F(x_t)-\nabla F(y_{t,j})\|&\le L\|x_t-y_{t,j}\| = L\|\delta_{t,j}\|.
\end{align*}
Thus for $t\ge r_j$ and any $\eta>0$, we have
\begin{equation}
  \label{eq:sum-bound-1}
\begin{aligned}
  \|\nabla F(x_t)-\nabla F(x_{r_j})\|^2
  & \le (1+\eta^{-1})\left\|\sum_{i=r_j}^{t-1}\bigl(\nabla F(y_{i+1,j})-\nabla F(y_{i,j})\bigr)\right\|^2 \\
  &\quad+ (1+\eta)\|\nabla F(x_t)-\nabla F(y_{t,j})\|^2 \\
  & \le 4 L(1+\eta^{-1})\sum_{i=r_j}^{t-1} \|y_{i+1,j}-y_{i,j}\|(\|\nabla F(x_{i})\| + L\|\delta_{i,j}\|)\\
  & \quad +2L^2(1+\eta^{-1})\sum_{i=r_j}^{t-1} \|y_{i+1,j}-y_{i,j}\|^2 + (1+\eta)L^2\|\delta_{t,j}\|^2
  =: \mathcal{R}_{t,j}.
\end{aligned}
\end{equation}
By construction, $\mathcal{R}_{t,j}\ge 0$ with $\mathcal{R}_{r_j,j}=0$ (since $\delta_{r_j,j}=0$).
For every $i\ge r_j$, we have
\begin{align*}
  \mathcal{R}_{i+1,j} - \mathcal{R}_{i,j}
  &= 4 L(1+\eta^{-1})\|y_{i+1,j}-y_{i,j}\|(\|\nabla F(x_{i})\| + L\|\delta_{i,j}\|)\\
  &\quad +2L^2(1+\eta^{-1})\|y_{i+1,j}-y_{i,j}\|^2 + (1+\eta)L^2 (\|\delta_{i+1,j}\|^2 - \|\delta_{i,j}\|^2),
\end{align*}
which captures the local contribution of the server update $x_i\to x_{i+1}$ to the error potential of the $j$-th gradient.
By Assumption~\ref{ass:stochastic-assumption}, we have
\begin{align*}
  \mathbb{E}[\|\delta_{i+1,j}\|^2 - \|\delta_{i,j}\|^2\mid\mathcal F_i]
  &= \mathbb{E}[\|\delta_{i,j} + \gamma\zeta_{j_i} + u_{i,j}\|^2 - \|\delta_{i,j}\|^2\mid\mathcal F_i]\\
  &= \mathbb{E}[2\langle \delta_{i,j}, \gamma\zeta_{j_i} + u_{i,j}\rangle + \|\gamma\zeta_{j_i} + u_{i,j}\|^2\mid\mathcal F_i]\\
  &\le 2\langle \delta_{i,j}, u_{i,j}\rangle + \gamma^2\sigma^2 + \|u_{i,j}\|^2.
\end{align*}
Notice that
\begin{align*}
  \|y_{i+1,j}-y_{i,j}\|&=\|-\gamma\nabla F(x_{i-\tau_i}) + u_{i,j}\|\le \gamma\|\nabla F(x_{i-\tau_i})\| + \|u_{i,j}\|,\\
  \|y_{i+1,j}-y_{i,j}\|^2&\le 2\gamma^2\|\nabla F(x_{i-\tau_i})\|^2 + 2\|u_{i,j}\|^2,
\end{align*}
and for $a,b>0$, Young's inequality gives
\begin{align*}
 \|\nabla F(x_{i-\tau_i})\|\|\delta_{i,j}\|&\le\frac{a}{2}\|\nabla F(x_{i-\tau_i})\|^2 + \frac{1}{2a}\|\delta_{i,j}\|^2,\\
 \|u_{i,j}\|\|\nabla F(x_{i})\|&\le\frac{b}{2}\|\nabla F(x_{i})\|^2+\frac{1}{2b}\|u_{i,j}\|^2.
\end{align*}
Substituting these inequalities into $\mathcal{R}_{i+1,j}-\mathcal{R}_{i,j}$ and taking conditional expectations given $\mathcal{F}_i$, we have
\begin{equation}
  \label{eq:sum-bound-2}
\begin{aligned}
\mathbb E[\mathcal{R}_{i+1,j}-\mathcal{R}_{i,j}\mid\mathcal F_i] &\le 4\gamma L(1+\eta^{-1})\left[\left(\frac{1}{2}+\frac{aL}{2}+\gamma L\right)\|\nabla F(x_{i-\tau_i})\|^2 + \left(\frac{1}{2}+\frac{b}{2\gamma}\right)\|\nabla F(x_i)\|^2\right]\\
&\quad + L^2(1+\eta)\bigg[\frac{2\gamma}{a\eta}\|\delta_{i,j}\|^2+\left(\frac{2}{\eta bL}+\frac{4}{\eta}+1\right)\|u_{i,j}\|^2+\frac{4}{\eta}\|u_{i,j}\|\|\delta_{i,j}\|\\
&\qquad \qquad \qquad \qquad + 2\langle\delta_{i,j},u_{i,j}\rangle +\gamma^2\sigma^2\bigg].
\end{aligned}
\end{equation}
To lower the upper bound on the right-hand side, we select $u_{i,j}=-\lambda \delta_{i,j}$ with $\lambda>0$ to be in the opposite direction of $\delta_{i,j}$, giving
\begin{align*}
\mathbb E[\mathcal{R}_{i+1,j}-\mathcal{R}_{i,j}\mid\mathcal F_i] &\le 4\gamma L(1+\eta^{-1})\left[\left(\frac{1}{2}+\frac{aL}{2}+\gamma L\right)\|\nabla F(x_{i-\tau_i})\|^2 + \left(\frac{1}{2}+\frac{b}{2\gamma}\right)\|\nabla F(x_i)\|^2\right]\\
&\quad + L^2(1+\eta)\Bigg[\left(\frac{2}{\eta bL}+\frac{4}{\eta}+1\right)\lambda^2+\left(\frac{4}{\eta}-2\right)\lambda+\frac{2\gamma}{a\eta}\Bigg]\|\delta_{i,j}\|^2\\
&\quad + L^2(1+\eta)\gamma^2\sigma^2.
\end{align*}
Now we can see that for any deterministic choice of $a,b,\eta,\lambda>0$ satisfying
\begin{equation}
\label{eq:lambda-condition}
\left(\frac{2}{\eta bL}+\frac{4}{\eta}+1\right)\lambda^2+\left(\frac{4}{\eta}-2\right)\lambda+\frac{2\gamma}{a\eta}\le0,
\end{equation}
the term involving $\|\delta_{i,j}\|^2$ is nonpositive and can be dropped. Denoting the remaining nonnegative terms by $B_i(a,b,\eta)$, we have
\[
\mathbb E[\mathcal R_{i+1,j}-\mathcal R_{i,j}\mid\mathcal F_i]
\le B_i(a,b,\eta).
\]
For fixed $\eta$, the variance term in $B_i(a,b,\eta)$ is $\mathcal O(\gamma^2L^2\sigma^2)$, gaining an additional factor of $\gamma L$ over the direct estimate in Appendix~\ref{app:direct-stochastic-complexity}.
As shown in Part~3, when $0<\gamma\leq\frac{1}{8WL}$, this additional factor of $\gamma L$ offsets the effect of repeated counting, as discussed in Section~\ref{sec:variance-control}.

\textbf{Part 2. Descent bound via a Lyapunov function.}

For $k\ge 0$, let $\mathcal P_k := \{j\ge 1 : r_j\le k,\; j\notin\{j_0,\ldots,j_{k-1}\}\}$ be the set of indices of gradients evaluated at parameter version at most $k$ that remain pending before the $k$-th server update, and let $\mathcal P_k^+ := \{j\ge 1 : r_j\le k,\; j\notin\{j_0,\ldots,j_k\}\} = \mathcal P_k\setminus\{j_k\}$ be the set of those that remain pending after the $k$-th server update.
In Algorithm~\ref{alg:standard-asgd}, $|\mathcal P_k^+|=W-1$ and $\mathcal P_k^+$ is determined by the history up to update $k$.
Since update $k$ removes $j_k$ from $\mathcal P_k$ and the newly launched gradient $j$ with $r_j=k+1$ satisfies $\mathcal R_{k+1,j}=0$, we have
\[
  \sum_{j\in\mathcal P_{k+1}}\mathcal R_{k+1,j} - \sum_{j\in\mathcal P_k}\mathcal R_{k,j}
  = -\mathcal R_{k,j_k} + \sum_{j\in\mathcal P_k^+}(\mathcal R_{k+1,j}-\mathcal R_{k,j}).
\]
Taking conditional expectation given $\mathcal F_k$ and applying Part~1 yields
\begin{equation}
  \label{eq:R-increment}
  \mathbb E\!\left[\sum_{j\in\mathcal P_{k+1}}\mathcal R_{k+1,j} - \sum_{j\in\mathcal P_k}\mathcal R_{k,j}\,\middle|\,\mathcal F_k\right]
  \le -\mathcal R_{k,j_k} + (W-1)B_k(a,b,\eta).
\end{equation}

Define the Lyapunov function
\[
  \Phi_k := F(x_k) - F^* + \frac{\gamma}{2}\sum_{j\in\mathcal P_k}\mathcal R_{k,j} \ge 0.
\]
Combining~\eqref{eq:stochastic-descent}, $\|\nabla F(x_k)-\nabla F(x_{r_{j_k}})\|^2 \le \mathcal R_{k,j_k}$ from~\eqref{eq:sum-bound-1}, and~\eqref{eq:R-increment}, we obtain
\begin{equation}
\label{eq:sum-stochastic-descent}
\begin{aligned}
  &\mathbb{E}[\Phi_{k+1} - \Phi_k \mid \mathcal F_k]\\
  &\quad = \mathbb{E}[F(x_{k+1}) - F(x_k)\mid\mathcal F_k]
     + \frac{\gamma}{2}\mathbb{E}\!\left[\sum_{j\in\mathcal P_{k+1}}\mathcal R_{k+1,j} - \sum_{j\in\mathcal P_k}\mathcal R_{k,j}\,\middle|\,\mathcal F_k\right]\\
  &\quad \le -\frac{\gamma}{2}\|\nabla F(x_k)\|^2 - \frac{\gamma}{2}(1-\gamma L)\|\nabla F(x_{k-\tau_k})\|^2
     + \frac{\gamma}{2}(W-1)B_k(a,b,\eta) + \frac{\gamma^2 L}{2}\sigma^2 \\
  &\quad = -\frac{\gamma}{2}\left(1-4\gamma L(W-1)(1+\eta^{-1})\left(\frac{1}{2}+\frac{b}{2\gamma}\right)\right)\|\nabla F(x_k)\|^2\\
  &\qquad - \frac{\gamma}{2}\left(1-\gamma L-4\gamma L(W-1)(1+\eta^{-1})\left(\frac{1}{2}+\frac{aL}{2}+\gamma L\right)\right)\|\nabla F(x_{k-\tau_k})\|^2\\
  &\qquad + \frac{\gamma^2 L}{2}\bigl(1+\gamma L(W-1)(1+\eta)\bigr)\sigma^2.
\end{aligned}
\end{equation}

\textbf{Part 3. Parameter selection and convergence bound.}

In~\eqref{eq:sum-stochastic-descent}, we seek to retain a descent term of order $\gamma\|\nabla F(x_k)\|^2$ and make the coefficient of $\|\nabla F(x_{k-\tau_k})\|^2$ nonpositive.
The variance term should remain $\mathcal O(\gamma^2L\sigma^2)$ with a constant independent of $W$.

In $B_k(a,b,\eta)$, decreasing $a$ reduces the coefficient of $\|\nabla F(x_{k-\tau_k})\|^2$, and decreasing $b$ reduces that of $\|\nabla F(x_k)\|^2$.
Either change increases the left-hand side of~\eqref{eq:lambda-condition}.
To balance these effects, we keep $aL$ and $\frac{b}{\gamma}$ of constant order by choosing
\[
  a=\frac{1}{2L},\qquad b=\frac{\gamma}{2}.
\]
Substituting these values into~\eqref{eq:lambda-condition} and multiplying by $\frac{\eta}{\lambda}$ gives
\[
  4\left(\frac{\lambda}{\gamma L}+\frac{\gamma L}{\lambda}\right)
  +(\eta+4)\lambda\le 2(\eta-2).
\]
The sum in parentheses is minimized at $\lambda=\gamma L$.
Substituting $u_{i,j}=-\gamma L\delta_{i,j}$ into the recursion in Part~1 yields the auxiliary sequence~\eqref{eq:auxiliary-sequence}.
With this choice of $\lambda$, condition~\eqref{eq:lambda-condition} reduces to
\[
  (\eta+4)\gamma L\le 2(\eta-6).
\]
Since $\gamma L>0$, this requires $\eta>6$.
Increasing $\eta$ relaxes the stepsize restriction but increases the factor $1+\eta$ in the variance term of~\eqref{eq:sum-stochastic-descent}.
We take $\eta=7$, the smallest integer greater than $6$.
With this choice,~\eqref{eq:lambda-condition} is equivalent to
\[
  \gamma L\le\frac{2}{11}.
\]

The variance term in~\eqref{eq:sum-stochastic-descent} now takes the form
\[
  \frac{\gamma^2L}{2}\bigl(1+8\gamma L(W-1)\bigr)\sigma^2.
\]
The additional variance term from repeated counting does not exceed the original variance term if
\[
  8\gamma L(W-1)\le 1.
\]

Comparing the coefficients of the two gradient terms in~\eqref{eq:sum-stochastic-descent} shows that, after taking expectations and summing over $k$, at least half of the descent $\mathbb E[D_N]$ is retained if
\[
  \frac{48}{7}\gamma L(W-1)\le 1
  \qquad\text{and}\qquad
  \frac{16}{7}(3+4\gamma L)\gamma L(W-1)\le 1-\gamma L.
\]
The second condition implies the first. Since
\[
  \frac{16}{7}(3+4\gamma L)\le 8
  \qquad\Longleftrightarrow\qquad
  \gamma L\le\frac{1}{8},
\]
all the above conditions hold if
\[
  \gamma L\le\frac{1}{8},
  \qquad 8\gamma L(W-1)\le 1-\gamma L.
\]
Thus, a single sufficient condition for all $W\ge 1$ is
\[
  0<\gamma\le\frac{1}{8WL}.
\]
Under this stepsize condition,~\eqref{eq:sum-stochastic-descent} gives
\[
  \mathbb E[\Phi_{k+1}-\Phi_k\mid\mathcal F_k]
  \le -\frac{\gamma}{4}\bigl(\|\nabla F(x_k)\|^2+(1-\gamma L)\|\nabla F(x_{k-\tau_k})\|^2\bigr)
     +\frac{\gamma^2L\sigma^2}{2}+4\gamma^3L^2(W-1)\sigma^2.
\]
All initial computations start at $x_0$, so $\mathcal R_{0,j}=0$ for $j\in\mathcal P_0$ and $\Phi_0=F(x_0)-F^*=\Delta_0$.
Taking expectations, summing over $k=0,\ldots,N-1$, and using $\Phi_N\ge F(x_N)-F^*$ yields
\[
  \mathbb E[F(x_N)]-F(x_0)
  \le \mathbb E[\Phi_N]-\Phi_0
  \le -\frac{1}{2}\mathbb E[D_N]+\frac{N\gamma^2L\sigma^2}{2}+4N\gamma^3L^2(W-1)\sigma^2.
\]
Since $8\gamma L(W-1)\le 1$, the two variance terms in~\eqref{eq:auxiliary-descent-bound} sum to at most $N\gamma^2L\sigma^2$.
Dropping the nonpositive delayed-gradient term and using $F(x_N)\ge F^*$ gives
\[
  \frac{1}{N}\sum_{k=0}^{N-1}\mathbb E\|\nabla F(x_k)\|^2
  \le \frac{4\Delta_0}{\gamma N}+4\gamma L\sigma^2.
\]
\end{proof}

\subsection{Proof of Theorem~\ref{thm:weighted-pending}}
\label{pf:weighted-pending}
The following lemma extends the auxiliary-sequence estimate in the proof of Theorem~\ref{thm:stochastic-convergence} to time-varying stepsizes and conditionally unbiased updates.
It also applies to the aggregated gradients in Appendix~\ref{sec:aggregation-stochastic-convergence}.

\begin{lemma}
\label{lem:variable-step-task-error}
Suppose Assumption~\ref{ass:obj-assumption} holds, let $\{\mathcal G_k\}_{k\ge 0}$ be a filtration, and suppose a sequence $\{x_k\}_{k\ge 0}\subset\mathbb R^d$ adapted to $\{\mathcal G_k\}_{k\ge 0}$ satisfies
\[
  x_{k+1} = x_k - \tilde\gamma_k(u_k + \epsilon_k), \qquad k\ge 0,
\]
where $\tilde\gamma_k\in(0,\frac{1}{8L}]$ and $u_k\in\mathbb R^d$ are $\mathcal G_k$-measurable, and $\epsilon_k\in\mathbb R^d$ satisfies $\mathbb E[\epsilon_k\mid\mathcal G_k]=0$.
Then for every computation $j$ launched at $x_{r_j}$, there exists a nonnegative, $\mathcal G_k$-measurable process $\{\mathcal R_{k,j}\}_{k\ge r_j}$ such that $\mathcal R_{r_j,j}=0$,
\begin{equation}
  \label{eq:task-potential-dom}
  \|\nabla F(x_k) - \nabla F(x_{r_j})\|^2 \le \mathcal R_{k,j}, \qquad \forall k\ge r_j,
\end{equation}
and for every $k\ge r_j$,
\begin{equation}
  \label{eq:task-potential-inc}
  \mathbb E[\mathcal R_{k+1,j} - \mathcal R_{k,j}\mid\mathcal G_k] \le B_k,
\end{equation}
where the $j$-independent upper bound $B_k$ is given by
\[
  B_k := 4L\tilde\gamma_k\bigl(\|\nabla F(x_k)\|^2 + \|u_k\|^2\bigr)
         + 8L^2\tilde\gamma_k^2\mathbb E[\|\epsilon_k\|^2\mid\mathcal G_k].
\]
\end{lemma}
\begin{proof}
Fix a computation $j$ with read index $r_j$ and define the auxiliary sequence $\{y_{t,j}\}_{t\ge r_j}$ by
\[
  y_{t,j} = x_t + \delta_{t,j},
  \qquad \delta_{r_j,j} = 0,
  \qquad \delta_{t+1,j} = (1 - L\tilde\gamma_t)\delta_{t,j} + \tilde\gamma_t\epsilon_t \quad (t\ge r_j).
\]
Note that $\tilde\gamma_t\epsilon_t = x_t - x_{t+1} - \tilde\gamma_t u_t$ is $\mathcal G_{t+1}$-measurable, so $\delta_{k,j}$ is $\mathcal G_k$-measurable for all $k\ge r_j$.
Moreover, $y_{t+1,j}-y_{t,j} = -\tilde\gamma_t u_t - L\tilde\gamma_t\delta_{t,j}$ cancels $\epsilon_t$.
We apply the same bounds as in Part~1 of the proof of Theorem~\ref{thm:stochastic-convergence}, using the parameters $(a,b,\lambda,\eta)=(\frac{1}{2L},\frac{\tilde\gamma_t}{2},L\tilde\gamma_t,7)$ from Part~3 of that proof and replacing the constant stepsize $\gamma$ at step $t$ by the $\mathcal G_t$-measurable stepsize $\tilde\gamma_t$. This yields $\|\nabla F(x_k)-\nabla F(x_{r_j})\|^2 \le \mathcal R_{k,j}$, where
\begin{align*}
  \mathcal R_{k,j}
  &:= \sum_{t=r_j}^{k-1}\left[
        \frac{24}{7}L\tilde\gamma_t\|\nabla F(x_t)\|^2
        + \frac{8}{7}L\tilde\gamma_t(3+4L\tilde\gamma_t)\|u_t\|^2
        + \frac{32}{7}L^3\tilde\gamma_t(3+L\tilde\gamma_t)\|\delta_{t,j}\|^2
      \right] \\
  &\quad + 8L^2\|\delta_{k,j}\|^2
\end{align*}
satisfies $\mathcal R_{r_j,j}=0$ and is nonnegative and $\mathcal G_k$-measurable.
Since $\mathbb E[\epsilon_k\mid\mathcal G_k]=0$ gives $\mathbb E[\|\delta_{k+1,j}\|^2-\|\delta_{k,j}\|^2\mid\mathcal G_k] = -L\tilde\gamma_k(2-L\tilde\gamma_k)\|\delta_{k,j}\|^2 + \tilde\gamma_k^2\mathbb E[\|\epsilon_k\|^2\mid\mathcal G_k]$, taking conditional expectations yields
\begin{align*}
  \mathbb E[\mathcal R_{k+1,j}-\mathcal R_{k,j}\mid\mathcal G_k]
  &= \frac{24}{7}L\tilde\gamma_k\|\nabla F(x_k)\|^2
     + \frac{8}{7}L\tilde\gamma_k(3+4L\tilde\gamma_k)\|u_k\|^2 \\
  &\quad + \frac{8}{7}L^3\tilde\gamma_k(11L\tilde\gamma_k-2)\|\delta_{k,j}\|^2
     + 8L^2\tilde\gamma_k^2\mathbb E[\|\epsilon_k\|^2\mid\mathcal G_k].
\end{align*}
Since $L\tilde\gamma_k\le\frac{1}{8}<\frac{2}{11}$, we have $11L\tilde\gamma_k-2<0$, $\frac{24}{7}<4$, and $\frac{8}{7}(3+4L\tilde\gamma_k)\le 4$, which implies~\eqref{eq:task-potential-inc}.
\end{proof}

\begin{proof}[Proof of Theorem~\ref{thm:weighted-pending}]
Write~\eqref{eq:worker-weighted-asgd} as $x_{k+1}=x_k-\gamma_{i_k}(\nabla F(x_{k-\tau_k})+\zeta_{j_k})$.
By~\eqref{eq:pending-weight-budget}, $0<\gamma_{i_k}\le\frac{1}{8L}$, and under Assumption~\ref{ass:stochastic-assumption}, Lemma~\ref{lem:variable-step-task-error} applies with $\mathcal G_k=\mathcal F_k$, $\tilde\gamma_k=\gamma_{i_k}$, $u_k=\nabla F(x_{k-\tau_k})$, $\epsilon_k=\zeta_{j_k}$, and $\mathbb E[\|\zeta_{j_k}\|^2\mid\mathcal F_k]\le\sigma^2$.
By $L$-smoothness, Assumption~\ref{ass:stochastic-assumption}, and~\eqref{eq:task-potential-dom} on $j_k$, we obtain
\begin{equation}
\label{eq:weighted-descent-step}
\begin{aligned}
  \mathbb E[F(x_{k+1})-F(x_k)\mid\mathcal F_k]
  &\le -\frac{\gamma_{i_k}}{2}\|\nabla F(x_k)\|^2
       -\frac{\gamma_{i_k}}{2}(1-L\gamma_{i_k})\|\nabla F(x_{k-\tau_k})\|^2\\
  &\quad + \frac{\gamma_{i_k}}{2}\mathcal R_{k,j_k}
       + \frac{L\gamma_{i_k}^2\sigma^2}{2}.
\end{aligned}
\end{equation}

With $\mathcal P_k$ as defined in Appendix~\ref{pf:stochastic-convergence}, define the Lyapunov function
\[
  \widetilde\Phi_k := F(x_k) - F^* + \frac{1}{2}\sum_{j\in\mathcal P_k}\gamma_{w(j)}\mathcal R_{k,j} \ge 0,
\]
where $w(j)$ denotes the index of the worker executing computation $j$.

At update $k$, the new computation replacing $j_k$ has zero initial potential.
Summing~\eqref{eq:task-potential-inc} over the remaining computations with weights $\gamma_{w(j)}$ gives
\begin{equation}
\label{eq:weighted-pending-inc}
\begin{aligned}
  \mathbb E\!\left[\sum_{j\in\mathcal P_{k+1}}\gamma_{w(j)}\mathcal R_{k+1,j}-\sum_{j\in\mathcal P_k}\gamma_{w(j)}\mathcal R_{k,j}\,\middle|\,\mathcal F_k\right]
  &\le -\gamma_{i_k}\mathcal R_{k,j_k} + \biggl(\sum_{j\in\mathcal P_k\setminus\{j_k\}}\gamma_{w(j)}\biggr)B_k \\
  &= -\gamma_{i_k}\mathcal R_{k,j_k} + S_{-i_k}B_k,
\end{aligned}
\end{equation}
where $S_{-i_k}:=\sum_{i\neq i_k}\gamma_i$.

Adding half of~\eqref{eq:weighted-pending-inc} to~\eqref{eq:weighted-descent-step} cancels $\frac{\gamma_{i_k}}{2}\mathcal R_{k,j_k}$.
Using the bound on $B_k$ from Lemma~\ref{lem:variable-step-task-error} then yields
\begin{align*}
  \mathbb E[\widetilde\Phi_{k+1}-\widetilde\Phi_k\mid\mathcal F_k]
  &\le -\frac{\gamma_{i_k}}{2}\|\nabla F(x_k)\|^2
       -\frac{\gamma_{i_k}}{2}(1-L\gamma_{i_k})\|\nabla F(x_{k-\tau_k})\|^2
       + \frac{L\gamma_{i_k}^2\sigma^2}{2} + \frac{S_{-i_k}}{2}B_k \\
  &\le -\frac{\gamma_{i_k}}{2}(1-4L S_{-i_k})\|\nabla F(x_k)\|^2
       -\frac{\gamma_{i_k}}{2}(1-L\gamma_{i_k}-4L S_{-i_k})\|\nabla F(x_{k-\tau_k})\|^2\\
  &\quad + L\gamma_{i_k}^2\sigma^2\bigl(\frac{1}{2}+4L S_{-i_k}\bigr).
\end{align*}
Since $\gamma_{i_k}+S_{-i_k}=\sum_{i=1}^W\gamma_i\le\frac{1}{8L}$, we have $1-4L S_{-i_k}\ge\frac{1}{2}$, $1-L\gamma_{i_k}-4L S_{-i_k}\ge 1-4L(\gamma_{i_k}+S_{-i_k})\ge\frac{1}{2}$, and $\frac{1}{2}+4L S_{-i_k}\le 1$.
Hence
\[
  \mathbb E[\widetilde\Phi_{k+1}-\widetilde\Phi_k\mid\mathcal F_k]
  \le -\frac{\gamma_{i_k}}{4}\|\nabla F(x_k)\|^2 + L\gamma_{i_k}^2\sigma^2.
\]
Because all initial computations start at $x_0$, we have $\mathcal R_{0,j}=0$ for all $j\in\mathcal P_0$ and thus $\widetilde\Phi_0=\Delta_0$.
Taking expectations, summing over $k=0,\ldots,N-1$, and using $\widetilde\Phi_N\ge 0$ yield the desired bound.
\end{proof}

\subsection{Proof of Corollary~\ref{cor:fixed-speed-time}}
\label{pf:fixed-speed-time}
\begin{proof}
Since $L$-smoothness implies $\|\nabla F(x_0)\|^2\leq 2L\Delta_0$, it suffices to consider $0<\varepsilon\leq 2L\Delta_0$.
Recall that the workers are indexed in nondecreasing order of their computation times $0<h_1\le\cdots\le h_W$, and that
\[
  m_* \in \arg\min_{1\le m\le W}
  \frac{m+\frac{\sigma^2}{\varepsilon}}{\sum_{i=1}^m \frac{1}{h_i}}.
\]
Each worker $i$ uses a constant stepsize $\gamma_i=\gamma\alpha_i$, where
\[
  \alpha_i =
  \begin{cases}
    \displaystyle\frac{1}{2W}+\frac{1}{2m_*}, & i\le m_*,\\[6pt]
    \displaystyle\frac{1}{2W}, & i>m_*.
  \end{cases}
\]
Since the weights sum to one, we have $\sum_{i=1}^{W}\gamma_i=\gamma\leq\frac{1}{8L}$.

As in Corollary~\ref{cor:fixed-speed-time}, $N(T)$ denotes the number of server updates completed by time $T$, and their cumulative weight is
\[
  S(T)=\sum_{k=0}^{N(T)-1}\alpha_{i_k},
\]
where $i_k$ denotes the index of the worker whose gradient is used at update $k$.
Once a deterministic tie-breaking rule is fixed as in Section~\ref{sec:problem-setting}, the computation times $h_1,\ldots,h_W$ uniquely determine both $N(T)$ and $(i_k)_{k\geq 0}$.
For $S(T)>0$, applying Theorem~\ref{thm:weighted-pending} with $N=N(T)$ and dividing by $\gamma S(T)$ gives
\begin{equation}
  \label{eq:worker-weighted-output-bound}
  \begin{aligned}
    \frac{1}{S(T)}\sum_{k=0}^{N(T)-1}\alpha_{i_k}\mathbb E\|\nabla F(x_k)\|^2
    &\le \frac{4\Delta_0}{\gamma S(T)}
       + 4L\gamma\sigma^2\frac{\sum_{k=0}^{N(T)-1}\alpha_{i_k}^2}{S(T)} \\
    &\le \frac{4\Delta_0}{\gamma S(T)}+\frac{4L\gamma\sigma^2}{m_*},
  \end{aligned}
\end{equation}
where the last inequality uses $\alpha_i\le\frac{1}{m_*}$ for every worker $i$.

To ensure that the right-hand side of~\eqref{eq:worker-weighted-output-bound} is at most $\varepsilon$, it suffices to bound each term by $\frac{\varepsilon}{2}$.
When $\sigma>0$, bounding the variance term by $\frac{\varepsilon}{2}$ requires
\[
  \gamma\leq\frac{\varepsilon m_*}{8L\sigma^2}.
\]
Combining this with $\gamma\leq\frac{1}{8L}$ gives the stepsize choice in Corollary~\ref{cor:fixed-speed-time}.
When $\sigma=0$, the variance term vanishes, and we take $\gamma=\frac{1}{8L}$.

With $\gamma$ chosen as above, it remains to determine $T$ such that the first term is at most $\frac{\varepsilon}{2}$, i.e.,
\[
  S(T)\geq\frac{8\Delta_0}{\gamma\varepsilon}.
\]

Each worker $i$ completes $\lfloor\frac{T}{h_i}\rfloor$ gradient computations by time $T$.
Notice that
\[
  S(T)=\sum_{i=1}^W\alpha_i\left\lfloor\frac{T}{h_i}\right\rfloor
  \ge \frac{1}{2m_*}\sum_{i=1}^{m_*}\left\lfloor\frac{T}{h_i}\right\rfloor
  \ge \frac{T}{2m_*}\sum_{i=1}^{m_*}\frac{1}{h_i}-\frac{1}{2}.
\]
To ensure that $S(T)\geq\frac{8\Delta_0}{\gamma\varepsilon}$, it suffices to choose $T$ such that
\[
  \frac{T}{2m_*}\sum_{i=1}^{m_*}\frac{1}{h_i}-\frac{1}{2}
  \geq \frac{8\Delta_0}{\gamma\varepsilon}.
\]
We therefore take
\[
  T=\frac{m_*}{\sum_{i=1}^{m_*}\frac{1}{h_i}}
  \left(1+\frac{16\Delta_0}{\gamma\varepsilon}\right).
\]
The stepsize in Corollary~\ref{cor:fixed-speed-time} satisfies
\[
  \frac{m_*}{\gamma}
  =8L\max\left\{m_*,\frac{\sigma^2}{\varepsilon}\right\}
  \leq 8L\left(m_*+\frac{\sigma^2}{\varepsilon}\right).
\]
Since $\gamma\leq\frac{1}{8L}$ and $\varepsilon\leq 2L\Delta_0$, we have $\frac{\Delta_0}{\gamma\varepsilon}\geq 4$.
Combining these bounds gives
\[
  \begin{aligned}
    T
    &=\mathcal O\!\left(
      \frac{\Delta_0}{\gamma\varepsilon}
      \frac{m_*}{\sum_{i=1}^{m_*}\frac{1}{h_i}}
    \right)=\mathcal O\!\left(
      \frac{L\Delta_0}{\varepsilon}
      \frac{m_*+\frac{\sigma^2}{\varepsilon}}{\sum_{i=1}^{m_*}\frac{1}{h_i}}
    \right).
  \end{aligned}
\]
The result follows from the definition of $m_*$.
\end{proof}

\begin{remark}
The equal split in~\eqref{eq:positive-mixture-weights} is chosen for simplicity.
Distributing any fixed fraction $\theta\in(0,1)$ of the total weight uniformly among all workers and the remainder uniformly among the $m_*$ fastest workers yields the same time complexity up to a constant factor depending on $\theta$.
\end{remark}

\subsection{Proof of Theorem~\ref{thm:aggregation-stochastic-convergence}}
\label{sec:aggregation-stochastic-convergence}
\begin{proof}
Let $\mathcal B_k:=\{j_{k,1},\ldots,j_{k,K}\}$ and $\bar g_k:=\frac{1}{K}\sum_{j\in\mathcal B_k}\nabla F(x_{r_j})$.
Then $x_{k+1}=x_k-\gamma(\bar g_k+\bar\zeta_k)$.
Since $\gamma\le\frac{K}{8WL}\le\frac{1}{8L}$, Lemma~\ref{lem:variable-step-task-error} applies under Assumption~\ref{ass:aggregation} with $\mathcal G_k=\bar{\mathcal F}_k$, $\tilde\gamma_k=\gamma$, $u_k=\bar g_k$, and $\epsilon_k=\bar\zeta_k$.
By $L$-smoothness, Assumption~\ref{ass:aggregation}, convexity of $\|\cdot\|^2$, and~\eqref{eq:task-potential-dom},
\begin{equation}
  \label{eq:agg-one-step-descent}
  \begin{aligned}
  \mathbb{E}[F(x_{k+1}) - F(x_k)\mid\bar{\mathcal{F}}_k]
  &\le -\frac{\gamma}{2}\|\nabla F(x_k)\|^2 - \frac{\gamma}{2}(1-\gamma L)\|\bar g_k\|^2
       + \frac{\gamma}{2}\|\nabla F(x_k) - \bar g_k\|^2 + \frac{\gamma^2 L}{2K}\sigma^2 \\
  &\le -\frac{\gamma}{2}\|\nabla F(x_k)\|^2 - \frac{\gamma}{2}(1-\gamma L)\|\bar g_k\|^2
       + \frac{\gamma}{2K}\sum_{j\in\mathcal B_k}\mathcal R_{k,j} + \frac{\gamma^2 L}{2K}\sigma^2.
  \end{aligned}
\end{equation}

Define the pending index sets
\[
  \bar{\mathcal P}_k := \{j\ge 1 : r_j\le k\}\setminus\bigcup_{t=0}^{k-1}\mathcal B_t,
  \qquad
  \bar{\mathcal P}_k^+ := \bar{\mathcal P}_k\setminus\mathcal B_k.
\]
Each batch starts with $W$ pending computations, including those queued at busy workers.
With in-batch restarts, each of the first $K-1$ arrivals triggers a new assignment at $x_k$.
Just before update $k$, $\bar{\mathcal P}_k$ still includes the computations in $\mathcal B_k$, so
\[
  |\bar{\mathcal P}_k|=
  \begin{cases}
    W, & \text{without in-batch restarts},\\
    W+K-1, & \text{with in-batch restarts}.
  \end{cases}
\]
In either case, $|\mathcal B_k|=K$ implies
\[
  |\bar{\mathcal P}_k^+|=|\bar{\mathcal P}_k|-K\le W-1.
\]
Since the restart rule fixes the number of assignments at each iterate, $\mathcal B_0,\ldots,\mathcal B_k$ determine $\bar{\mathcal P}_k^+$, making it $\bar{\mathcal F}_k$-measurable.

Each new computation $j$ with $r_j=k+1$ satisfies $\mathcal R_{k+1,j}=0$.
Applying~\eqref{eq:task-potential-inc} to each $j\in\bar{\mathcal P}_k^+$ gives
\[
  \mathbb E\!\left[\sum_{j\in\bar{\mathcal P}_{k+1}}\mathcal R_{k+1,j} - \sum_{j\in\bar{\mathcal P}_k}\mathcal R_{k,j}\,\middle|\,\bar{\mathcal F}_k\right]
  \le -\sum_{j\in\mathcal B_k}\mathcal R_{k,j} + |\bar{\mathcal P}_k^+|B_k
  \le -\sum_{j\in\mathcal B_k}\mathcal R_{k,j} + (W-1)B_k,
\]
where the definition of $B_k$ in Lemma~\ref{lem:variable-step-task-error} and Assumption~\ref{ass:aggregation} give $B_k\le 4\gamma L(\|\nabla F(x_k)\|^2+\|\bar g_k\|^2)+\frac{8\gamma^2L^2\sigma^2}{K}$.

Define the Lyapunov function $\bar\Phi_k := F(x_k) - F^* + \frac{\gamma}{2K}\sum_{j\in\bar{\mathcal P}_k}\mathcal R_{k,j} \ge 0$.
Combining~\eqref{eq:agg-one-step-descent} with the increment bound above cancels $\frac{\gamma}{2K}\sum_{j\in\mathcal B_k}\mathcal R_{k,j}$ and yields
\begin{equation}
\label{eq:extension-sum-stochastic-descent}
\begin{aligned}
  \mathbb E[\bar\Phi_{k+1}-\bar\Phi_k\mid\bar{\mathcal F}_k]
  &\le -\frac{\gamma}{2}\|\nabla F(x_k)\|^2 - \frac{\gamma}{2}(1-\gamma L)\|\bar g_k\|^2
       + \frac{\gamma^2 L}{2K}\sigma^2 + \frac{\gamma(W-1)}{2K}B_k \\
  &\le -\frac{\gamma}{2}\left(1 - 4\frac{W-1}{K}\gamma L\right)\|\nabla F(x_k)\|^2
       -\frac{\gamma}{2}\left(1 - \gamma L - 4\frac{W-1}{K}\gamma L\right)\|\bar g_k\|^2 \\
  &\quad + \frac{\gamma^2 L}{2K}\left(1 + 8\frac{W-1}{K}\gamma L\right)\sigma^2.
\end{aligned}
\end{equation}
The stepsize bound gives $\gamma L\le\frac{1}{8}$ and $\frac{4(W-1)\gamma L}{K}\le\frac{1}{2}$.
Dropping the nonpositive term involving $\|\bar g_k\|^2$ in~\eqref{eq:extension-sum-stochastic-descent} then yields
\[
  \mathbb E[\bar\Phi_{k+1}-\bar\Phi_k\mid\bar{\mathcal F}_k]
  \le -\frac{\gamma}{4}\|\nabla F(x_k)\|^2 + \frac{\gamma^2 L}{K}\sigma^2.
\]
Since $\bar\Phi_0=\Delta_0$ and $\bar\Phi_N\ge 0$, taking expectations and summing over $k=0,\ldots,N-1$ completes the proof.
\end{proof}
%%%%%%%%%%%%%%%%%%%%%%%%%%%%%%%%%%%%%%%%%%%%%%%%%%%%%%%%%%%%%%%%%%%%%%%%%%%%%%%
%%%%%%%%%%%%%%%%%%%%%%%%%%%%%%%%%%%%%%%%%%%%%%%%%%%%%%%%%%%%%%%%%%%%%%%%%%%%%%%

\end{document}